\documentclass[11pt,reqno]{amsart}
\usepackage[T1]{fontenc}
\usepackage{lmodern,amsmath,amssymb,amsthm,mathrsfs,microtype}
\usepackage[margin=2.5cm]{geometry}
\usepackage{xcolor}
\usepackage[colorlinks=true,linkcolor=blue!42!black,citecolor=blue!42!black,urlcolor=blue!42!black]{hyperref}

\numberwithin{equation}{section}

\newtheorem{thm}{Theorem}[section]
\newtheorem{prop}[thm]{Proposition}
\newtheorem{lem}[thm]{Lemma}
\theoremstyle{definition}
\newtheorem{example}[thm]{Example}
\theoremstyle{remark}
\newtheorem{rem}[thm]{Remark}

\newcommand{\PP}{\mathbb{P}}
\newcommand{\OO}{\mathcal{O}}
\newcommand{\QQ}{\mathbb{Q}}
\newcommand{\ZZ}{\mathbb{Z}}
\newcommand{\RR}{\mathbb{R}}
\newcommand{\CC}{\mathbb{C}}

\DeclareMathOperator{\Coh}{Coh}
\DeclareMathOperator{\Hom}{Hom}
\DeclareMathOperator{\Ext}{Ext}
\DeclareMathOperator{\Pic}{Pic}
\DeclareMathOperator{\Gr}{Gr}
\DeclareMathOperator{\rk}{rk}
\DeclareMathOperator{\ch}{ch}
\DeclareMathOperator{\ord}{ord}
\DeclareMathOperator{\im}{im}
\DeclareMathOperator{\length}{length}
\DeclareMathOperator{\Exp}{Exp}

\title[Two proofs of the Choi--van Garrel--Katz--Takahashi conjecture]{Two proofs of the Choi--van Garrel--Katz--Takahashi conjecture}
\hypersetup{pdftitle={Two proofs of the Choi–van Garrel–Katz–Takahashi conjecture}}
\author{Lutian Zhao}
\address{Kavli IPMU, The University of Tokyo, Japan}
\hypersetup{pdfauthor={Lutian Zhao}}
\date{}

\begin{document}

\begin{abstract}
Let $\beta$ be a nonzero effective divisor class on a smooth complex del Pezzo surface $S$, and put $w=(-K_S)\cdot\beta$. We give two sheaf-theoretic proofs that the Poincar\'e polynomial of the moduli space $M_{\beta,1}$ of stable pure one-dimensional sheaves of class $\beta$ and Euler characteristic one is divisible by $1+q+\cdots+q^{w-1}$. When $M_{\beta,1}$ is nonempty, the quotient is palindromic of degree $2p_a(\beta)$ and has nonnegative coefficients. The first proof uses Bridgeland wall-crossing on $S$ from an empty chamber and induction on the discriminant, yielding divisibility for every Euler characteristic coprime to $w$. The second proof uses a relative Fourier--Mukai transform on a rational elliptic surface. Cyclic permutation in the blowup formula forces vanishing at every nontrivial $w$-th root of unity and wall-crossing preserves these zeros as the polarization varies.
\end{abstract}

\maketitle

\section{Introduction}

Let $S$ be a smooth complex del Pezzo surface, so that its anticanonical divisor $H := -K_S$ is ample. For a nonzero effective divisor class $\beta$ on $S$, let
\[
 w := H\cdot\beta > 0, \qquad
 g := p_a(\beta) = 1 + \frac{1}{2}(\beta^2 - w), \qquad
 d_\beta := 1 + \beta^2 = 2g + w - 1.
\]
For $a \in \ZZ$, let $M_{\beta,a}$ be Simpson's projective moduli space \cite{Sim} of $H$-Gieseker semistable pure one-dimensional sheaves $F$ on $S$ with $c_1(F) = \beta$ and $\chi(F) = a$. Purity means that $F$ has one-dimensional support and no nonzero subsheaf of finite length. The Hilbert polynomial of $F$ with respect to $H$ is
\[
 \chi\bigl(F \otimes \OO_S(mH)\bigr) = w m + a,
\]
so $H$-Gieseker semistability is equivalent to slope semistability:
\[
 \mu_H(G) \le \mu_H(F) \quad\text{for all } 0 \ne G \subsetneq F,
 \qquad \mu_H(G) := \frac{\chi(G)}{H\cdot c_1(G)},
\]
with strict inequality for stability. We write $M_\beta := M_{\beta,1}$ and denote the Poincar\'e polynomial (in $q$, recording half the cohomological degree) and $q$-integer by
\[
 P_{\beta,a}(q) := \sum_{j \ge 0} \dim H^{2j}(M_{\beta,a},\QQ)\, q^j,
 \qquad P_\beta := P_{\beta,1},
 \qquad [k]_q := 1 + q + \cdots + q^{k-1} \quad (k \ge 1).
\]

\begin{thm}\label{thm:main}
Let $S$ be a smooth complex del Pezzo surface and let $\beta$ be a nonzero effective divisor class on $S$ with $w = (-K_S)\cdot\beta$ and $g = p_a(\beta)$. Then the Poincar\'e polynomial of $M_\beta$ satisfies
\begin{equation}\label{eq:mainfactor}
 P_\beta(q) = [w]_q\, Q_\beta(q), \qquad Q_\beta(q) \in \ZZ_{\ge 0}[q].
\end{equation}
Moreover, if $M_\beta \ne \varnothing$, then
\[
 \deg Q_\beta = 2g, \qquad Q_\beta(q) = q^{2g}\, Q_\beta(q^{-1}),
\]
while for $M_\beta = \varnothing$ we have $Q_\beta = 0$.
\end{thm}

The factor $[w]_q$ is the Poincar\'e polynomial of $\PP^{w-1}$. For a plane cubic the projective space is visible: fix a point of $\PP^2$ and the cubics through it form $\PP^8$. Le Potier's description identifies this incidence variety with the sheaf moduli space \cite{LePotier}. Here $w=9$, and the base $\PP^2$ contributes the quotient. For an arbitrary curve class we ask what forces the same factor when the sheaves are described only by their stability and their support.

The first proof also allows the Euler characteristic to vary.

\begin{prop}\label{surface:coprime}
If $w = H\cdot\beta > 0$ and $\gcd(w,a) = 1$, then
\[
 [w]_q \mid P_{\beta,a}(q) \qquad\text{in }\ZZ[q],
\]
and when $M_{\beta,a} \ne \varnothing$ the quotient $Q_{\beta,a}(q) := P_{\beta,a}(q)/[w]_q$ lies in $\ZZ_{\ge 0}[q]$, has degree $2g$, and satisfies $Q_{\beta,a}(q) = q^{2g}\, Q_{\beta,a}(q^{-1})$.
\end{prop}

Choi, van Garrel, Katz and Takahashi conjectured divisibility by $[w]_q$ with a palindromic quotient for line classes ($g=0$, $w=1$), conic classes ($g=0$, $w=2$), and nef and big classes. They computed the polynomial by stable pairs for $g\le2$ in this range, with one exception in their genus-two formula \cite[Theorem~4.13 and Conjecture~4.15]{CVGKT}. For that class, $\beta=-2K_S$ on a degree-one surface, $w=2$ and Poincar\'e duality in odd complex dimension gives the factor $1+q$.

On $\PP^2$, let $L$ be the line class. Choi and Chung exhibited the factor $[18]_q$ in $P_{6L}$ \cite[Theorem~3.5]{ChoiChung}. Iena observed the factor $[3d]_q$ for $1\le d\le6$ \cite{Iena}, and Bousseau proved that $3d$ divides the topological Euler characteristic $\chi_{\rm top}(M_{dL,1})$ in every degree \cite[Theorem~1.13]{Bou23}.

Guo and Wu proved polynomial divisibility on $\PP^2$ in all degrees \cite[Theorem~1.3]{GW}. For general $S$, they deduced divisibility from Bousseau's conjectural refined sheaves/Gromov--Witten correspondence for a smooth anticanonical curve \cite[Conjecture~8.16]{Bou20}. Their argument uses the all-genus local/relative correspondence of Bousseau, Fan, Guo and Wu \cite{BFGW}. On $\PP^2$ the required refined correspondence follows from Bousseau's theorem and Maulik and Shen's $\chi$-independence theorem \cite{Bou23,MaulikShen}. Guo and Wu state the conjecture for every nonzero effective class, following a discussion with Choi and van Garrel \cite[Conjecture~1.1 and its footnote]{GW}.

For ample $\beta$, Maulik and Shen on toric del Pezzo surfaces and Yuan on arbitrary del Pezzo surfaces proved that the intersection cohomology of $M_{\beta,a}$ is independent of $a$ \cite[Theorem~0.1]{MaulikShen}, \cite[Theorem~1.4]{YuanChi}. Smoothness in the coprime case therefore gives $P_{\beta,a}=P_{\beta,1}$ when $\gcd(a,w)=1$. Section~\ref{sec:surface} applies also to nonample effective classes. For a related projective-space factor in quiver moduli, see Bousseau and Wu \cite[Theorems~1.7, 1.11 and Remark~1.12]{BWQuiver}, building on Reineke and Weist \cite{ReiWei}, and the comparison in \cite[Remark~1.5]{GW}.

\subsection*{Why the factor occurs}

\emph{Change the stability condition.} Start in a chamber where the moduli space is empty and move to the chamber of stable sheaves. To see what a wall contributes, fix two nonisomorphic stable factors $A,B$ of the same phase in $(0,1)$, with total rank zero and total first Chern class $\beta$. There are two ways to form an extension: one keeps $A$ as a subobject, the other keeps $B$. The nonsplit extensions, up to automorphisms of the factors, form
\[
 \PP\Ext^1_S(B,A),\qquad \PP\Ext^1_S(A,B).
\]
Let $u=\dim\Ext^1_S(B,A)$ and $v=\dim\Ext^1_S(A,B)$. The $\Hom$ groups vanish by stability and the higher extension groups by \cite[Theorem~7.8]{MozStab}. Since $\rk(B)=-\rk(A)$, Riemann--Roch gives
\[
 u-v=\chi_S(A,B)-\chi_S(B,A)
     =\rk(A)\,H\cdot\bigl(c_1(A)+c_1(B)\bigr)=w\rk(A).
\]
Exchange $A$ and $B$ if necessary so that $u\ge v$. If $u=v$ the two contributions cancel. Otherwise, writing $r=\rk(A)>0$, their difference is
\[
 [u]_q-[v]_q=q^v[wr]_q=q^v[w]_q(1+q^w+\cdots+q^{(r-1)w}),
 \qquad [0]_q:=0.
\]
The rank $r$ can vary with the wall, but $w$ is fixed by the class of the sheaves we are counting. At a wall with several or repeated factors, Mozgovoy's wall-crossing formula replaces this difference by iterated commutators \cite[Theorem~7.10]{MozStab}. In Section~\ref{sec:surface} we construct the empty chamber by comparing with line bundles, following Bousseau's argument on the plane \cite[Lemma~4.10 and Theorem~5.9]{Bou}. Induction on the discriminant shows that the contributions at each wall still vanish at all $w$-th roots of order greater than two, even in the presence of multiple-cover denominators. For even $w$, Poincar\'e duality gives the remaining zero at $q=-1$.

\emph{Turn the intersection number into a rank.} For the second proof take $\chi(F)=1$. Blow up the base points of an anticanonical pencil to obtain a rational elliptic surface $Y$. A sheaf in the transformed curve class restricts to a sheaf of length $w$ on a general elliptic fiber. The Fourier--Mukai transform along that fiber turns a sheaf of length $w$ into a vector bundle of rank $w$. For the resulting torsion-free sheaf $V$ on $Y$, Yoshioka's comparison \cite[Proposition~3.2]{Yos22} gives
\[
 \rk V=w,\qquad c_1(V)\cdot f=0,\qquad -c_1(V)\cdot e=w-1,
\]
where $f$ is a fiber and $e$ is the exceptional section of the last blowup.

How do modifications along $e$ contribute? In the blowup formula of Yoshioka and Mozgovoy \cite[Proposition~3.4]{YosBl}, \cite[Corollary~7.7]{Moz}, the terms are indexed by $w$ integers with sum $w-1$. Group them by cyclic rotation. Each orbit has length $w$, since repeating a shorter block would give a common divisor of $w$ and $w-1$. At a nontrivial $w$-th root $q=s^2=\zeta$, moving the first entry $a_1$ to the end multiplies its term by $\zeta^{w-1-wa_1}=\zeta^{-1}$. The sum over one orbit is its initial weight times
\[
 1+\zeta^{-1}+\cdots+\zeta^{-(w-1)}=0.
\]
Section~\ref{sec:elliptic} uses Manschot and Mozgovoy's pole bound \cite[Theorems~1.1 and~4.1]{MM} to show that the factor from the surface before the blowup is regular at $\zeta$. Mozgovoy's change-of-polarization formula \cite[Proposition~7.1]{Moz} carries the zero to the chamber corresponding to $M_\beta$. These roots account for every factor of $[w]_q$. For related results on signatures under blowup and elliptic genera at roots of unity, see G\"ottsche \cite[Corollaries~4.6--4.7]{Gottsche} and Liu \cite[Theorem~5.6]{Liu}.

\subsection*{The factor and the quotient}

Section~\ref{sec:conclusion} deduces the symmetry and nonnegativity of $Q_\beta$, and identifies $Q_\beta(1)$ with the normalized genus-zero Gopakumar--Vafa invariant. The two appendices address geometric questions left by the factorization. Appendix~\ref{app:extension} asks what happens when one adjoins a fixed smooth anticanonical curve to a sheaf. The choices over each $F\in M_\beta$ form a projective space of dimension $w-1$. Counting the same extensions by their middle terms gives a formula for a weighted sum of strata in $M_{\beta-K_S}$ with a factor $[w]_q^2$.

Appendix~\ref{app:hyperplane} asks how to recover $Q_\beta$ from the support map $h:M_\beta\to|\beta|$. Impose one general linear condition on the support, and denote the resulting moduli space by $M_\Lambda$. For $\beta$ nef and big, $w>1$, and $2g<w$, passing from $M_\beta$ to $M_\Lambda$ replaces $[w]_q$ by $[w-1]_q$ and preserves $Q_\beta$. Thus the hyperplane section detects the quotient. At $2g=w$ one must also count finitely many projective spaces contained in the hyperplane.

\subsection*{Geometry of the sheaf moduli space}

For a pure one-dimensional sheaf $F$ on $S$ with $c_1(F) = \beta$ and $\chi(F) = a$, write $w'=H\cdot c_1(F')$ for the degree of a nonzero proper subsheaf $F'\subset F$. If $w'=w$, the quotient has positive finite length, so $\chi(F')<\chi(F)$ and the slope inequality is strict. If $w'<w$, equality of slopes would give $w\chi(F')=aw'$. Hence
\[
 \gcd(w,a) = 1 \quad\Longrightarrow\quad
 \text{$H$-Gieseker semistability $\Longleftrightarrow$ stability}.
\]
In particular, for $a = 1$ stability is independent of the ample polarization \cite[\S 3.1]{CVGKT}:
\begin{equation}\label{blow:stability}
\begin{aligned}
 F \text{ stable}
 &\ \Longleftrightarrow\ \chi(F') \le 0 \quad\text{for all } 0 \ne F' \subsetneq F \\
 &\ \Longleftrightarrow\ \chi(Q) \ge 1 \quad\text{for all nonzero quotients } F \twoheadrightarrow Q.
\end{aligned}
\end{equation}
When $\gcd(w,a) = 1$ and $M_{\beta,a} \ne \varnothing$, the moduli space $M_{\beta,a}$ is smooth, projective, and connected \cite[\S 2.1 and Corollary~10]{Mark}, \cite[Proposition~3.3]{CVGKT}, with
\begin{equation}\label{eq:basicgeometry}
 \Ext^2_S(F,F) = 0, \qquad
 \dim M_{\beta,a} = \dim\Ext^1_S(F,F) = 1 + \beta^2 = d_\beta.
\end{equation}
Since $S$ is rational, Markman's theorem \cite[Theorem~1(3)]{Mark} yields $H^{2j+1}(M_{\beta,a},\QQ) = 0$. By purity for smooth projective varieties, the compactly supported Hodge--Deligne polynomial $E_s(Z) := E_c(Z; s, s)$ satisfies
\begin{equation}\label{eq:weightP}
 E_s(M_{\beta,a}) = P_{\beta,a}(s^2), \qquad q = s^2.
\end{equation}

\subsection*{Notation and conventions}

\begin{itemize}
\item For a complex variety $Z$, the compactly supported Hodge--Deligne polynomial is
\[
 E_c(Z; u, v) := \sum_{k,i,j} (-1)^k h^{i,j}\bigl(H_c^k(Z,\QQ)\bigr)\, u^i v^j,
 \qquad E_s(Z) := E_c(Z; s, s),
\]
where $h^{i,j}$ denotes the Hodge number of the graded piece of weight $i+j$. Here $s$ records the weight. For smooth projective $Z$ the weight equals the cohomological degree, and we write $q=s^2$ as in \eqref{eq:weightP}. For a quotient stack $[R/{\rm GL}_N]$, we set $E_s([R/{\rm GL}_N]) := E_s(R)/E_s({\rm GL}_N)$.
\item For a smooth projective surface $Z$, we write $K_{\rm num}(Z) := K_0(\Coh(Z))/\operatorname{rad}\chi_Z$ for the numerical Grothendieck group, obtained by quotienting by the radical of the Euler pairing
\[
 \chi_Z(A,B) := \sum_{j \in \ZZ} (-1)^j \dim\Hom_{D^b(Z)}(A, B[j]),
 \qquad \langle \alpha, \delta \rangle_Z := \chi_Z(\alpha,\delta) - \chi_Z(\delta,\alpha).
\]
Here $A[k]$ denotes the cohomological shift $\mathcal{H}^i(A[k]) = \mathcal{H}^{i+k}(A)$, and we write $\chi(\eta) := \chi_Z(\OO_Z, \eta)$ and $\langle -,- \rangle := \langle -,- \rangle_S$.
\item For a pure one-dimensional sheaf $F$ on a smooth projective surface $Z$, its support divisor is
\[
 h(F) := \sum_C \length_{\OO_{Z,\eta_C}}(F_{\eta_C})\, C \in |\det F|,
\]
where $\det F$ denotes the determinant line bundle and $C$ runs over the irreducible curves in the support of $F$ with generic point $\eta_C$, and $|D| := \PP(H^0(Z,\OO_Z(D)))$ denotes the complete linear system. For any vector space $V$, $\PP(V)$ parametrizes one-dimensional subspaces of $V$, with $\PP(0) = \varnothing$.
\item For a rational function $f(s)$ and $s_0 \in \CC^*$, $\ord_{s_0} f$ denotes the order of vanishing of $f$ at $s_0$ (negative at a pole, with $\ord_{s_0}(0) := +\infty$).
\item For a formal series $A$, the expressions $[x^\gamma]A$ and $[z^mT^u]A$ denote its coefficients of $x^\gamma$ and $z^mT^u$, respectively, and $[A,B] := AB - BA$ denotes the commutator.
\end{itemize}

\section{First proof: Wall-crossing on the del Pezzo surface}\label{sec:surface}

We work on the del Pezzo surface $S$ with anticanonical polarization $H = -K_S$ and prove Proposition~\ref{surface:coprime} via Bridgeland wall-crossing. Let $\Gamma := K_{\rm num}(S)$. For $\eta \in \Gamma$ with Chern character $\ch(\eta) = (\rk\eta, c_1(\eta), \ch_2(\eta))$, we set
\[
 r_\eta := \rk\eta, \qquad
 d_\eta := H\cdot c_1(\eta), \qquad
 c_\eta := \int_S \ch_2(\eta),
\]
dropping the subscript when $\eta$ is fixed. Since $K_S = -H$ and $\chi(\OO_S) = 1$, Hirzebruch--Riemann--Roch gives
\begin{equation}\label{eq:euler}
 \chi(\eta) = r_\eta + \frac{1}{2} d_\eta + c_\eta, \qquad
 \langle \alpha, \delta \rangle = r_\alpha d_\delta - r_\delta d_\alpha.
\end{equation}
In particular, for the sheaf class $\gamma \in \Gamma$ with $(r_\gamma, c_1(\gamma), \chi(\gamma)) = (0, \beta, a)$, we have
\[
 r_\gamma = 0, \qquad d_\gamma = w, \qquad
 \langle \alpha, \gamma - \alpha \rangle = w r_\alpha.
\]

\subsection{The large-volume chamber}

We begin by recalling the geometric Bridgeland stability conditions $\sigma_{b,t} = (\mathcal{A}_b, Z_{b,t})$ on $D^b(\Coh(S))$ for $b \in \RR$ and $t > 0$, associated to the real divisor classes $bH$ and $tH$ \cite[\S 2]{ArcBer}, \cite[\S 6.2]{MacSch}. Using the normalized slope $\mu_H(V) := \frac{H\cdot c_1(V)}{H^2 \rk V}$ for nonzero torsion-free sheaves $V$, the torsion pair $(\mathcal{T}_b, \mathcal{F}_b)$ on $\Coh(S)$ is defined by
\begin{align*}
 \mathcal{T}_b &:= \bigl\{T \in \Coh(S) \mid \mu_H^-(T/T_{\rm tors}) > b\bigr\}, \\
 \mathcal{F}_b &:= \bigl\{F \in \Coh(S) \mid F \text{ is torsion-free and } \mu_H^+(F) \le b\bigr\},
\end{align*}
where $T_{\rm tors}$ is the maximal torsion subsheaf of $T$ and $\mu_H^+$ and $\mu_H^-$ are the maximal and minimal Harder--Narasimhan slopes. We take $\mu_H^+(0)=-\infty$ and $\mu_H^-(0)=+\infty$, so every torsion sheaf belongs to $\mathcal T_b$. The tilted heart is the extension closure $\mathcal{A}_b := \langle \mathcal{F}_b[1], \mathcal{T}_b \rangle$, and the central charge is
\begin{equation}\label{eq:central}
 Z_{b,t}(\eta) := -c_\eta + b d_\eta + \frac{H^2}{2}(t^2 - b^2) r_\eta + i t x_\eta,
 \qquad x_\eta := d_\eta - H^2 b r_\eta.
\end{equation}
For fixed $\sigma = \sigma_{b,t}$ we write $Z_\sigma := Z_{b,t}$, and for $0 \ne U \in \mathcal{A}_b$ we set $Z_\sigma(U) := Z_\sigma([U])$, $x_U := x_{[U]}$, and $\phi(U) := \frac{1}{\pi}\arg Z_\sigma(U) \in (0,1]$ (with $\arg \in (0,\pi]$). An object $U \in \mathcal{A}_b$ is $\sigma$-semistable (resp.\ $\sigma$-stable) if $\phi(V) \le \phi(U)$ (resp.\ $\phi(V) < \phi(U)$) for every $0 \ne V \subsetneq U$ in $\mathcal{A}_b$.

Next, recall that the discriminant of $\eta \in \Gamma$ is defined by
\begin{equation}\label{eq:disc}
 \Delta(\eta) := d_\eta^2 - 2 H^2 r_\eta c_\eta \in \ZZ.
\end{equation}
By \cite[Theorem~6.13]{MacSch}, every $\sigma_{b,t}$-semistable object $U$ satisfies $\Delta(U) \ge 0$ (for slope-semistable torsion-free sheaves this follows from the Hodge index theorem and Bogomolov's inequality: $d^2 - 2H^2 r c \ge H^2(c_1^2 - 2rc) \ge 0$). Moreover, for every $n \in \ZZ$, the line bundle $L_n := \OO_S(nH)$ has $\Delta(L_n) = 0$ and is $\sigma_{b,t}$-stable for all $(b,t)$ \cite[Lemma~6.28]{MacSch}, lying in $\mathcal{A}_b$ as $L_n$ for $n > b$ and as $L_n[1]$ for $n \le b$.

\begin{lem}\label{lem:large}
Let $\gamma \in \Gamma$ satisfy $r_\gamma = 0$, $c_1(\gamma) = \beta$, and $\chi(\gamma) = a$ with $\gcd(w,a) = 1$. At $b = c_\gamma/w = a/w - 1/2$ and $t > w/H^2$, the moduli stack of $\sigma_{b,t}$-semistable objects of class $\gamma$ and phase $1/2$ coincides with the moduli stack of stable sheaves defining $M_{\beta,a}$. The same identification holds on an open neighborhood of $(b,t)$, using the phase $\arg Z_{b,t}(\gamma)/\pi$.
\end{lem}

\begin{proof}
Applying Bertram and Martinez's rank-zero large-volume comparison \cite[Proposition~6.3]{BerMar} with both ample classes equal to $H$, the stability vector is
\[
 \bigl(1,\; -K_S/2 - (a/w)H,\; -\tau\bigr) = (1, -bH, -\tau),
 \qquad \tau := \frac{H^2}{2}(t^2 - b^2).
\]
Observe that their central charge agrees with \eqref{eq:central} after scaling the imaginary part by $t > 0$, which preserves the ordering of phases. Consequently, for $t \gg 0$ the $\sigma_{b,t}$-semistable objects of class $\gamma$ in $\mathcal{A}_b$ are precisely the $H$-Gieseker semistable sheaves (all of which are stable since $\gcd(w,a) = 1$), and this identification holds in families by \cite[Lemma~3.31]{Huy}.

On the other hand, by Maciocia's wall bound \cite[Proposition~3.10]{Maciocia}, every wall for $\gamma$ lies below $t = (H\cdot\beta)/H^2 = w/H^2$. Hence the region $t > w/H^2$ lies in a single chamber, and at $b = c_\gamma/w$ we have $Z_{b,t}(\gamma) = i t w$.
\end{proof}

\subsection{An open set with empty moduli}

The following lemma gives the starting chamber for the induction. We compare phases of line bundles as in the proof of Kodaira vanishing \cite{ArcBer}, \cite[Theorem~7.4]{MacSch}. Bousseau obtained empty regions in the scattering diagram for the plane \cite[Lemma~4.10]{Bou}. Here the congruences modulo $m$ determine the two line bundles.

\begin{lem}\label{lem:empty}
Let $m > 2$ be an integer, and let $\eta \in \Gamma$ satisfy $\Delta(\eta) \ge 0$, $\{(b,t) \in \RR \times \RR_{>0} \mid x_\eta > 0\} \ne \varnothing$, and
\begin{equation}\label{eq:congruences}
 m \mid r_\eta, \qquad m \mid d_\eta, \qquad m \nmid 2\chi(\eta).
\end{equation}
Then there exists a nonempty open subset of $\{(b,t) \in \RR \times \RR_{>0} \mid x_\eta > 0\}$ on which the moduli space of $\sigma_{b,t}$-semistable objects of class $\eta$ and phase $\arg Z_{b,t}(\eta)/\pi$ is empty.
\end{lem}

\begin{proof}
We solve $\Re Z_{b,t}(\eta) = 0$ with $x_\eta > 0$:
\[
 b(t) :=
 \begin{cases}
  c_\eta / d_\eta, & r_\eta = 0 \text{ (so $d_\eta > 0$)}, \\
  \dfrac{d_\eta - \sqrt{\Delta(\eta) + (H^2 r_\eta t)^2}}{H^2 r_\eta}, & r_\eta \ne 0.
 \end{cases}
\]
As $t \downarrow 0$, we have $b(t) \to b_0 \in \RR$ with $2c_\eta = 2b_0 d_\eta - H^2 b_0^2 r_\eta$. If $b_0 \in \ZZ$, then \eqref{eq:congruences} would imply $m \mid 2c_\eta$ and hence $m \mid (2r_\eta + d_\eta + 2c_\eta) = 2\chi(\eta)$, a contradiction. Thus $n - 1 < b_0 < n$ for some $n \in \ZZ$.

Now, for $t > 0$ sufficiently small, we have $n - 1 < b(t) < n$ and $t < \min(n - b(t),\, b(t) - n + 1)$, so $L_n, L_{n-1}[1] \in \mathcal{A}_{b(t)}$ are $\sigma_{b(t),t}$-stable with
\[
 \Re Z(L_n) = \frac{H^2}{2}\bigl(t^2 - (n - b)^2\bigr) < 0, \qquad
 \Re Z(L_{n-1}[1]) = \frac{H^2}{2}\bigl((b - n + 1)^2 - t^2\bigr) > 0.
\]
Suppose for contradiction that $U \in \mathcal{A}_{b(t)}$ is $\sigma_{b(t),t}$-semistable of class $\eta$. Since $\Re Z(U) = 0$, it follows that $\phi(L_{n-1}[1]) < \phi(U) < \phi(L_n)$, whence
\begin{align*}
 j \le 0 &\ \Longrightarrow\ \Hom(L_n, U[j]) = 0, \\
 j \ge 1 &\ \Longrightarrow\ \Hom(L_n, U[j])^\vee \simeq \Hom(U, L_{n-1}[2-j]) = 0
\end{align*}
by Serre duality (as $L_n \otimes K_S = L_{n-1}$). Therefore $\chi_S(L_n, U) = 0$. On the other hand, \eqref{eq:euler} and \eqref{eq:congruences} yield
\begin{equation}\label{eq:lneuler}
 \chi_S(L_n, U)
 = \chi(\eta) - n d_\eta + \frac{H^2 n(n-1)}{2}\, r_\eta
 \equiv \chi(\eta) \not\equiv 0 \pmod{m},
\end{equation}
a contradiction. Since the strict phase inequalities are open in $(b,t)$, the lemma follows.
\end{proof}

\begin{rem}
For the original case $a = 1$ and $w > 2$, we have $b = 1/w - 1/2 \in (-1,0)$, so $n = 0$, the two line bundles are $\OO_S$ and $\OO_S(K_S)$, and \eqref{eq:lneuler} reduces to $\chi(U) = 1$.
\end{rem}

\subsection{Mozgovoy's formula on a ray}\label{sec:hall}

We now set up the wall-crossing series in the quantum torus. Following Mozgovoy \cite[(105)--(106)]{MozStab} (where the formal square root of $[\mathbb{A}^1]$ is sent to $-s$), we consider the quantum torus with basis $\{e_\alpha \mid \alpha \in \Gamma\}$ and multiplication
\begin{equation}\label{eq:torus}
 e_\alpha e_\delta = (-s)^{\langle\alpha,\delta\rangle} e_{\alpha+\delta}, \qquad
 [e_\alpha, e_\delta] = (-1)^\ell (s^\ell - s^{-\ell}) e_{\alpha+\delta},
 \qquad \ell := \langle\alpha,\delta\rangle.
\end{equation}
For $\sigma = \sigma_{b,t}$ and an open ray $\lambda \subset \mathbb{H} := \{z \in \CC \mid \Im z > 0\}$, let $\mathfrak{M}_\sigma(\eta)$ be the moduli stack of $\sigma$-semistable objects of class $\eta$ in $\mathcal{A}_b$, and set
\begin{equation}\label{eq:aseries}
\begin{aligned}
 A_{\sigma,\lambda} &:= 1 + \sum_{Z_\sigma(\eta) \in \lambda}
 (-s)^{\chi_S(\eta,\eta)} E_s\bigl(\mathfrak{M}_\sigma(\eta)\bigr)\, e_\eta, \\
 \log A_{\sigma,\lambda} &=: \sum_{Z_\sigma(\eta) \in \lambda} a_\sigma(\eta; s)\, e_\eta,
\end{aligned}
\end{equation}
where $\log$ is the ordinary formal logarithm at constant term $1$ in the product \eqref{eq:torus}. By the support bound used in Proposition~\ref{prop:propagate}, each fixed-class coefficient $a_\sigma(\eta; s)$ is a finite sum and hence a rational function of $s$ \cite[\S 5.1]{MozStab}.

Next, by Mozgovoy's wall-crossing theorem \cite[Theorem~7.10]{MozStab} (which applies whenever $-K_S$ is nef), the phase-ordered product of the series $A_{\sigma,\lambda}$ over any open angular sector of width less than $\pi$ is locally constant in $\sigma$ as long as no contributing ray crosses the boundary of the sector \cite[\S 2.3, Definition~3]{KonSoi}.

Call $\sigma = \sigma_{b,t}$ \emph{generic} if any two classes $\alpha, \delta \in \Gamma$ with $Z_\sigma(\alpha), Z_\sigma(\delta)$ on the same open ray in $\mathbb{H}$ have proportional triples $(r,d,c)$. Indeed, the alignment condition $\Re Z_{b,t}(\alpha)\, x_\delta = \Re Z_{b,t}(\delta)\, x_\alpha$ holds identically in $(b,t)$ if and only if $(r_\alpha, d_\alpha, c_\alpha)$ and $(r_\delta, d_\delta, c_\delta)$ are proportional. Comparing the $t^2$-term gives $r_\alpha d_\delta = r_\delta d_\alpha$. Since $x_\alpha,x_\delta>0$, the two pairs $(r,d)$ are nonzero and proportional. Substitution in the remaining terms gives the same proportionality for $c_\alpha,c_\delta$. Hence generic points are dense, and at any generic $\sigma$ the pairing \eqref{eq:euler} vanishes identically on every ray $\lambda \subset \mathbb{H}$, so the monomials on $\lambda$ commute.

For $\lambda\subset\mathbb H$, neither $\lambda$ nor $-\lambda$ contains $Z_\sigma(\OO_x)=-1$, the charge of a skyscraper sheaf. Since $-K_S$ is ample, Mozgovoy's Theorem~7.8 gives $\Ext^2(U,V)=0$ for semistable objects of the same phase on $\lambda$ \cite{MozStab}. At a generic $\sigma$ the Euler form on this ray is symmetric by \eqref{eq:euler}. Thus Mozgovoy's intersection cohomology formula \cite[(207)--(210)]{MozStab}, building on \cite{MeiRei,Mei}, applies. In the conventions of \eqref{eq:aseries} it reads
\[
 A_{\sigma,\lambda} = \Exp\!\left(
  \sum_{Z_\sigma(\alpha) \in \lambda}
  \frac{(-s)^{\chi_S(\alpha,\alpha)-1} IE_s\bigl(\overline{M_\sigma^{\rm st}(\alpha)}\bigr)}{s^{-1} - s}\, e_\alpha
 \right),
\]
where $\Exp(G) := \exp\bigl(\sum_{k \ge 1} \psi_k(G)/k\bigr)$ with Adams operators $\psi_k(f(s)e_\alpha) := f(s^k)e_{k\alpha}$, $\overline{M_\sigma^{\rm st}(\alpha)}$ is the closure of the stable locus in the coarse moduli space, and $IE_s(Z) := IE_c(Z; s, s)$ is the compactly supported intersection Hodge--Deligne polynomial (normalized so $IE_s = E_s$ on smooth varieties). For $m \ge 1$ we set $m\Gamma := \{m\alpha \mid \alpha \in \Gamma\}$, and call $0 \ne \eta \in \Gamma$ \emph{primitive} if $\eta \notin m\Gamma$ for all $m > 1$.

\begin{lem}\label{lem:poles}
Let $\sigma$ be generic, let $Z_\sigma(\eta)\in\lambda\subset\mathbb H$, and let $s_0 \in \CC^*$ be such that $s_0^2$ has multiplicative order $m > 1$.
\begin{enumerate}
\item $\ord_{s_0} a_\sigma(\eta; s) \ge 0$ if $\eta \notin m\Gamma$, and $\ord_{s_0} a_\sigma(\eta; s) \ge -1$ if $\eta \in m\Gamma$.
\item If $a_\sigma(\eta; s) \ne 0$, then there exists a $\sigma$-semistable object of class $\eta$.
\item If $\eta$ is primitive, then
\[
 (s^{-1} - s)\, a_\sigma(\eta; s)
 = (-s)^{\chi_S(\eta,\eta) - 1} IE_s\bigl(\overline{M_\sigma^{\rm st}(\eta)}\bigr).
\]
\end{enumerate}
\end{lem}

\begin{proof}
Taking the ordinary logarithm of the plethystic exponential above yields
\begin{equation}\label{eq:cover}
 a_\sigma(\eta; s)
 = \sum_{\substack{k \ge 1,\; \alpha \in \Gamma \\ k\alpha = \eta}}
 \frac{(-s^k)^{\chi_S(\alpha,\alpha)-1} IE_{s^k}\bigl(\overline{M_\sigma^{\rm st}(\alpha)}\bigr)}{k(s^{-k} - s^k)}.
\end{equation}
Here $IE_{s^k}(Z)=IE_c(Z;s^k,s^k)$ since $\psi_k$ also acts on the Hodge polynomial. A denominator vanishes at $s_0$ if and only if $m \mid k$, in which case the zero is simple, giving (1). In addition, a nonzero term requires $M_\sigma^{\rm st}(\alpha) \ne \varnothing$; taking the $k$-fold direct sum of a stable object of class $\alpha$ produces a $\sigma$-semistable object of class $\eta$, giving (2). Finally, if $\eta$ is primitive then only $k = 1$ appears in \eqref{eq:cover}, giving (3).
\end{proof}

\subsection{Orders under the quantum bracket}

Let $m > 2$ and let $s_0 \in \CC^*$ with $s_0^2$ of multiplicative order $m$. For $\eta \in \Gamma$, we define
\begin{equation}\label{eq:orders}
 \nu_m(\eta) :=
 \begin{cases}
  -1, & \eta \in m\Gamma, \\
   1, & m \mid r_\eta,\; m \mid d_\eta,\; m \nmid 2\chi(\eta), \\
   0, & \text{otherwise}.
 \end{cases}
\end{equation}
The first two cases are disjoint since $\eta \in m\Gamma \Longrightarrow m \mid \chi(\eta)$.

\begin{lem}\label{lem:bracket}
Let $u(s)$ and $z(s)$ be rational functions, with $\ord_{s_0} u\ge\nu_m(\alpha)$ and $\ord_{s_0} z\ge\nu_m(\delta)$. In the basis of \eqref{eq:torus}, the coefficient of $e_{\alpha+\delta}$ satisfies
\[
 \ord_{s_0}\bigl([e_{\alpha+\delta}]\, [u(s)e_\alpha,\, z(s)e_\delta]\bigr)
 \ge \nu_m(\alpha + \delta).
\]
\end{lem}

\begin{proof}
Let $\ell := \langle\alpha,\delta\rangle$. By \eqref{eq:torus}, the bracket vanishes if $\ell = 0$, while for $\ell \ne 0$ its scalar factor $(-1)^\ell(s^\ell - s^{-\ell})$ has a simple zero at $s_0$ whenever $m \mid \ell$. We distinguish two cases:
\begin{itemize}
\item If $\alpha \in m\Gamma$ (and symmetrically if $\delta \in m\Gamma$), then $m \mid \ell$ and $\nu_m(\alpha + \delta) = \nu_m(\delta)$, whence
\[
 \ord_{s_0}\bigl(u z (s^\ell - s^{-\ell})\bigr)
 \ge \nu_m(\alpha) + \nu_m(\delta) + 1 = \nu_m(\delta) = \nu_m(\alpha + \delta).
\]
\item If $\alpha, \delta \notin m\Gamma$, then $\ord_{s_0} u, \ord_{s_0} z \ge 0$. The only nontrivial case is $\nu_m(\alpha + \delta) = 1$, for which
\[
 (r_\delta, d_\delta) \equiv -(r_\alpha, d_\alpha) \pmod{m}
 \quad\Longrightarrow\quad
 \ell = r_\alpha d_\delta - r_\delta d_\alpha \equiv 0 \pmod{m},
\]
so $\ord_{s_0}(s^\ell - s^{-\ell}) = 1 = \nu_m(\alpha + \delta)$. \qedhere
\end{itemize}
\end{proof}

\subsection{The discriminant at a wall}

Consider $Z_{b,t}$ and $\Delta$ on the real space of triples $(r,d,c)$. By \eqref{eq:central} and \eqref{eq:disc},
\begin{equation}\label{eq:realbound}
 Z_{b,t}(r,d,c) = 0
 \quad\Longrightarrow\quad
 d = H^2 b r, \quad c = \frac{H^2}{2}(t^2 + b^2)r, \quad
 \Delta(r,d,c) = -(H^2 t r)^2.
\end{equation}
Thus $\Delta$ is negative definite on the kernel in $\RR^3$. By the quadratic form lemma \cite[Lemma~A.7]{BMS}, \cite[Lemma~5.29(3)--(4)]{MacSch}, the triples $(r,d,c)$ with $Z_{b,t}(r,d,c)$ on a fixed open ray in $\mathbb{H}$ and $\Delta \ge 0$ form a convex cone, and equality $\Delta(\alpha+\delta) = \Delta(\alpha)$ forces $\alpha, \delta$ to have proportional triples $(r,d,c)$. Consequently, for any two such classes $\alpha, \delta$,
\begin{equation}\label{eq:drop}
 \langle \alpha, \delta \rangle \ne 0
 \quad\Longrightarrow\quad
 \Delta(\alpha + \delta) > \max\bigl\{\Delta(\alpha),\, \Delta(\delta)\bigr\}.
\end{equation}

\begin{prop}\label{prop:propagate}
For every generic $\sigma = \sigma_{b,t}$ and every $\eta \in \Gamma$ with $x_\eta > 0$,
\[
 \ord_{s_0} a_\sigma(\eta; s) \ge \nu_m(\eta).
\]
\end{prop}

\begin{proof}
The first and third cases of \eqref{eq:orders} hold by Lemma~\ref{lem:poles}(1), and if $\Delta(\eta) < 0$ then $a_\sigma(\eta; s) = 0$ by Lemma~\ref{lem:poles}(2) and the Bogomolov inequality $\Delta \ge 0$. We prove the middle case of \eqref{eq:orders} simultaneously for all generic $\sigma$ by strong induction on $\Delta(\eta) \in \ZZ_{\ge 0}$.

Let $U_\eta=\{(b,t):t>0,\ x_\eta>0\}$, and fix any $\sigma_0\in U_\eta$. We compare the coefficients at two generic points $\sigma_1,\sigma_2$ sufficiently near $\sigma_0$. Take a sector in $\mathbb H$ of half-angle $\theta<\pi/2$ about the ray $\RR_{>0}Z_{\sigma_0}(\eta)$. The support property on the full numerical lattice $\Gamma$ is locally uniform \cite[Theorems~6.10 and~6.13]{MacSch}, \cite[Lemma~3.7]{MozStab}. For a fixed norm on $\Gamma\otimes_\ZZ\RR$ there is a constant $\kappa$ such that, for every nearby $\sigma'$ and all $\sigma'$-semistable classes $\alpha_i$ with charges in the sector and $\sum_i\alpha_i=\eta$,
\[
 \sum_i\|\alpha_i\|
 \le\kappa\sum_i |Z_{\sigma'}(\alpha_i)|
 \le \frac{\kappa}{\cos\theta}\,|Z_{\sigma'}(\eta)|.
\]
The second inequality is projection onto the middle ray. The right side is locally bounded, and nonzero lattice vectors have norm bounded below. Thus only finitely many classes and ordered decompositions can contribute in degree $\eta$. The same support bound keeps their limiting charges nonzero whenever they occur arbitrarily close to $\sigma_0$. Shrink the sector and the neighborhood so that every contributing class in the smaller sector has its $\sigma_0$-charge on the middle ray. Choose the two boundary rays to avoid all nonzero $\sigma_0$-charges of lattice classes, a countable set of directions.

Mozgovoy's continuity theorem \cite[Theorem~7.10]{MozStab} now identifies the ordered products of the ray series in the smaller sector at $\sigma_1$ and $\sigma_2$, to the degrees contributing to $\eta$. Taking ordinary logarithms, the linear term in degree $\eta$ on each side is $a_{\sigma_i}(\eta;s)$. By the Baker--Campbell--Hausdorff formula their difference is a finite rational linear combination of iterated brackets of length at least two.

Each input of a nonzero bracket comes from a nonzero logarithmic coefficient at $\sigma_1$ or $\sigma_2$. Lemma~\ref{lem:poles}(2) gives a semistable object of its class $\alpha$, hence $\Delta(\alpha)\ge0$. All inputs and their partial sums have $\sigma_0$-charges on the middle ray. Convexity keeps the partial sums in the cone $\Delta\ge0$. Every nonzero bracket has a nonzero pairing, so \eqref{eq:drop} at each bracket gives
\[
 0\le\Delta(\alpha)<\Delta(\eta)
\]
for every input. If $\Delta(\eta)=0$ there are no such brackets. Otherwise the induction hypothesis bounds all input orders, and Lemma~\ref{lem:bracket} applied at each bracket gives
\[
 \ord_{s_0}\bigl(a_{\sigma_2}(\eta;s)-a_{\sigma_1}(\eta;s)\bigr)
 \ge\nu_m(\eta)=1.
\]

Thus the value $a_\sigma(\eta;s_0)$, which is regular by Lemma~\ref{lem:poles}(1), is the same for all generic points in a neighborhood of each $\sigma_0\in U_\eta$. Generic points are dense, so these local values agree on overlaps. Since $U_\eta$ is convex, they give one value throughout $U_\eta$. It is zero at a generic point of the open set in Lemma~\ref{lem:empty}, by Lemma~\ref{lem:poles}(2). This proves the middle case of \eqref{eq:orders}.
\end{proof}

\begin{proof}[Proof of the divisibility in Proposition~\ref{surface:coprime}]
For $M_{\beta,a}=\varnothing$ the polynomial vanishes, and for $w=1$ the factor is $1$. Thus assume $M_{\beta,a} \ne \varnothing$ and $w > 1$. The class $\gamma$ with $(r_\gamma, c_1(\gamma), \chi(\gamma)) = (0, \beta, a)$ is primitive since $\gcd(w,a) = 1$. For a generic $\sigma$ in the chamber of Lemma~\ref{lem:large}, equations \eqref{eq:basicgeometry}, \eqref{eq:weightP}, and Lemma~\ref{lem:poles}(3) yield
\begin{equation}\label{eq:target}
 (s^{-1} - s)\, a_\sigma(\gamma; s) = (-s)^{-d_\beta} P_{\beta,a}(s^2),
 \qquad d_\beta = 1 + \beta^2.
\end{equation}
Now let $\zeta$ be a primitive $m$-th root of unity with $m \mid w$ and $m > 1$, and pick $s_0 \in \CC^*$ with $s_0^2 = \zeta$.
\begin{itemize}
\item If $m > 2$, then $\gcd(w,a) = 1 \Longrightarrow m \nmid 2a$, so $\nu_m(\gamma) = 1$ by \eqref{eq:orders}. Proposition~\ref{prop:propagate} and \eqref{eq:target} then give $P_{\beta,a}(\zeta) = 0$.
\item If $m = 2$, then $2 \mid w$, so $\beta^2 \equiv w \equiv 0 \pmod{2}$ by adjunction and $d_\beta = 1 + \beta^2$ is odd. Poincar\'e duality $P_{\beta,a}(q) = q^{d_\beta} P_{\beta,a}(q^{-1})$ therefore gives $P_{\beta,a}(-1) = 0$.
\end{itemize}
Hence $P_{\beta,a}(q)$ vanishes at all simple roots of the monic polynomial $[w]_q$, so $[w]_q \mid P_{\beta,a}(q)$ in $\ZZ[q]$.
\end{proof}

\section{Second proof: Hecke modifications on a rational elliptic surface}\label{sec:elliptic}

In this section we fix $\chi(F) = 1$ and give a second proof of the divisibility $[w]_q \mid P_\beta(q)$. Blowing up $S$ to a rational elliptic surface converts the anticanonical degree $w = (-K_S)\cdot\beta$ into the rank of a Fourier--Mukai transformed sheaf, and cyclic permutation in the blowup formula along the exceptional section yields the desired zeros at all nontrivial $w$-th roots of unity.

\subsection{Point blowups and the anticanonical pencil}\label{sec:blowups}

We first establish invariance of the moduli space under point blowups. For a smooth projective surface $Z$ and a nonzero effective divisor $D$ on $Z$, let $M_D(Z)$ denote the moduli space of stable pure one-dimensional sheaves with determinant $\OO_Z(D)$ and Euler characteristic $1$. On a rational surface, $\Pic(Z) \xrightarrow{\sim} H^2(Z,\ZZ)$, so $c_1$ determines the determinant, and the polarization independence for Euler characteristic one follows on every $Z$ from \eqref{blow:stability}.

The following blowup isomorphism generalizes \cite[Proposition~3.10 and Remark~3.11]{CVGKT} to arbitrary points (including the base point of an anticanonical pencil), combining their stability criterion with Rains's results on birational morphisms \cite{Rains}.

\begin{lem}\label{blow}
Let $p : \widetilde{Z} \to Z$ be the blowup of a smooth projective surface $Z$ at a point $z$, with exceptional curve $i : E \hookrightarrow \widetilde{Z}$. Then pullback and direct image induce inverse isomorphisms
\[
 p^* : M_D(Z) \xrightarrow{\ \sim\ } M_{p^*D}(\widetilde{Z}), \qquad
 h(p^*G) = p^* h(G) \quad\text{under } |D| \simeq |p^*D|.
\]
\end{lem}

\begin{proof}
Let $G \in M_D(Z)$. By \cite[Lemma~4.1 and Proposition~4.2]{Rains}, $G$ has a locally free resolution of length $1$, $p^*G$ is pure, and
\[
 Lp^*G = p^*G, \qquad Rp_* p^*G = G, \qquad \chi(p^*G) = \chi(G) = 1.
\]
Moreover, for any nonzero quotient $p^*G \twoheadrightarrow Q$, we have $R^1 p_* Q = 0$ since $R^1 p_* p^*G = 0$ and the fibers of $p$ have dimension at most $1$. By adjunction, $G \to p_*Q$ has nonzero image and finite-length cokernel, so \eqref{blow:stability} gives
\[
 \chi(Q) = \chi(p_*Q) \ge \chi\bigl(\im(G \to p_*Q)\bigr) \ge 1,
\]
whence $p^*G \in M_{p^*D}(\widetilde{Z})$. Conversely, a destabilizing saturated subsheaf of $G$ has pure quotient, so its pullback remains a subsheaf of $p^*G$ with the same Euler characteristic \cite[Proposition~3.7]{CVGKT}.

Now let $F \in M_{p^*D}(\widetilde{Z})$. A nonzero map $i_*\OO_E \to F$ would be injective by purity. Its image would have Euler characteristic $1$ and would be proper, since $p_*c_1(F)=D\ne0$. A nonzero map $F \to i_*\OO_E(-2)$ would have image of Euler characteristic at most $-1$. Hence \eqref{blow:stability} gives
\[
 \Hom(i_*\OO_E, F) = 0, \qquad \Hom\bigl(F, i_*\OO_E(-2)\bigr) = 0.
\]
Rains's Lemma~5.9 and Proposition~4.2 \cite{Rains} give $R^1 p_* F = 0$ and purity of $G := p_* F$. Thus $\chi(G)=1$. The line bundles $\det G$ and $\OO_Z(D)$ agree off $z$, hence on $Z$. Letting $K$ and $Q$ be the kernel and cokernel of $p^*G \to F$ (as in \cite[Proposition~3.9]{CVGKT}), both are supported on $E$ and $p_* K = 0$, so
\[
 \chi(Q) = \chi(K) = -\dim H^0(Z, R^1 p_* K) \le 0.
\]
Consequently, stability of $F$ forces $Q = 0$; then $c_1(K) = 0$ and purity of $p^*G$ force $K = 0$, so $p^* p_* F \xrightarrow{\sim} F$.

For a flat family over $T$, derived pullback or proper derived direct image along $p\times 1_T$ commutes with derived restriction to each parameter fiber. For the direct image this is derived base change in the product square over $T$. The transformed fibers are sheaves in degree zero by the argument above. The fiberwise flatness criterion therefore gives flat families of sheaves \cite[Lemma~3.31]{Huy}, and the adjunction maps, which are isomorphisms on all fibers, identify the two composites with the identity. Finally, the zeroth Fitting ideal commutes with pullback, giving $h(p^*G) = p^* h(G)$ under $|D| \simeq |p^*D|$ \cite[Remark~3.11]{CVGKT}.
\end{proof}

Now we blow up $K_S^2 - 1$ general points of $S$ to obtain a del Pezzo surface $X$ of degree $1$ (including when $S = \PP^1 \times \PP^1$). Every member of the anticanonical pencil $|{-K_X}|$ is integral of anticanonical degree $1$, and two distinct members meet transversely at the unique base point. Blowing up this base point yields $p : Y \to X$ and an elliptic fibration $b : Y \to C := \PP^1$ with exceptional section $e : C \to Y$ (whose divisor class we also denote by $e$) and fiber class $f$. Letting $\beta_Y$ be the total pullback of $\beta$ to $Y$, we have
\begin{equation}\label{eq:Yintersections}
 f = p^*(-K_X) - e = -K_Y, \qquad
 e^2 = -1, \qquad e\cdot f = 1, \qquad
 e\cdot\beta_Y = 0, \qquad f\cdot\beta_Y = w.
\end{equation}
Iterating Lemma~\ref{blow} identifies $M_\beta \simeq M_{\beta_Y}(Y)$ over $|\beta| \simeq |\beta_Y|$.

\subsection{Fourier--Mukai transform along the elliptic pencil}

By \cite[\S\S 1.2--1.3]{HR}, $Y$ is identified with the relative compactified Jacobian of rank $1$, degree $0$ torsion-free sheaves on the fibers of $b$. On an integral fiber $Y_t = b^{-1}(t)$, a point $x \in Y_t$ corresponds in our convention to $I_x \otimes \OO_{Y_t}(e(t))$, where $I_x$ is its ideal sheaf. On $Y \times_C Y$ with projections $p_1, p_2$ to $Y$, structure map $\pi := b \circ p_1 = b \circ p_2 : Y \times_C Y \to C$, and diagonal ideal $I_\Delta$, we consider the normalized Poincar\'e sheaf and relative Fourier--Mukai transform \cite[\S 6.2]{BBHR}, \cite[(1.0.1)]{LoMartinez}:
\[
 \mathscr{P} := I_\Delta \otimes p_1^*\OO_Y(e) \otimes p_2^*\OO_Y(e) \otimes \pi^*\OO_C(1),
 \qquad
 U(F) := Rp_{2*}\bigl(Lp_1^* F \otimes^L \mathscr{P}\bigr),
\]
normalized so that $\mathscr{P}|_{e \times_C Y} \simeq \mathscr{P}|_{Y \times_C e} \simeq \OO_Y$.

On the target side, for any integer $N > 1$, the divisor $J_N := e + Nf$ satisfies
\[
 J_N^2 = 2N - 1 > 0, \qquad J_N\cdot e = N - 1 > 0, \qquad J_N\cdot f = 1 > 0,
\]
and meets every other horizontal curve positively, hence is ample by Nakai--Moishezon. For a torsion-free sheaf $V$ of positive rank and a divisor class $L$, we write $\mu_L(V) := (L\cdot c_1(V))/\rk V$ for its $L$-slope. Yoshioka's moduli comparison \cite[Proposition~3.2]{Yos22} gives the following identification, including sheaves whose support contains a fiber. Hern\'andez Ruip\'erez and Mu\~noz Porras treated the locus with support finite over $C$ \cite[Theorem~3.16]{HR}. For related moduli of positive-rank sheaves of fiber degree zero see Lo and Martinez \cite[Theorem~5.12]{LoMartinez}. For $\beta_Y=e+gf$, $g\ge0$, the Hilbert-scheme identification is due to Yoshioka, as recorded in \cite[Proposition~4.8]{HST}.

\begin{prop}\label{prop:FM-fiber-chamber}
Let $\beta_Y$ be any effective divisor class on $Y$ with $w := \beta_Y \cdot f > 0$. For every sufficiently large integer $N$, the transform $U$ identifies $M_{\beta_Y}(Y)$ with the moduli space of $J_N$-slope-stable torsion-free sheaves on $Y$ in the class $U_*\gamma\in K_{\rm num}(Y)$. Here $U_*$ is the induced map and $\gamma$ is determined by rank $0$, first Chern class $\beta_Y$, and Euler characteristic $1$. For $F$ of this class,
\[
 \rk U(F) = w, \qquad c_1(U(F))\cdot f = 0, \qquad c_1(U(F))\cdot e = 1 - w.
\]
Under this identification, the support morphism sends a sheaf to the support divisor of its inverse transform.
\end{prop}

\begin{proof}
By the Chern character formula for the relative transform \cite[Proposition~3.2 and Corollary~3.3]{HR}, \cite[\S 6.2.6]{BBHR}, \cite[\S 2.3]{LoMartinez} and Riemann--Roch with $K_Y = -f$, any rank-zero sheaf $F$ with $c_1(F) = \beta_Y$ and $\chi(F) = 1$ satisfies
\begin{align*}
 \rk U(F) &= c_1(F)\cdot f = w, &
 c_1(U(F))\cdot f &= 0, \\
 c_1(U(F))\cdot e &= \int_Y \ch_2(F) - \frac{w}{2} = \chi(F) - w = 1 - w.
\end{align*}

Let $j : Y \times_C Y \hookrightarrow Y \times Y$ be the inclusion. Yoshioka's transform $\Psi$ has kernel $(j_*\mathscr{P})^\vee[1] := R\mathcal{H}\!om(j_*\mathscr{P}, \OO_{Y\times Y})[1]$. The fiber product is a Cartier divisor in $Y\times Y$ with normal bundle $\pi^*T_C$. The family $\mathscr P$ is flat over either copy of $Y$ with torsion-free fibers on integral Gorenstein curves, so it is maximal Cohen--Macaulay on the fiber product. Cartier divisor duality gives
\[
 R\mathcal{H}\!om_{Y\times Y}(j_*\mathscr{P}, \OO_{Y\times Y})[1]
 \simeq j_*\bigl(\mathscr{P}^* \otimes \pi^* T_C\bigr),
 \qquad \mathscr{P}^* := \mathcal{H}\!om_{Y\times_C Y}(\mathscr{P}, \OO_{Y\times_C Y}).
\]
Letting $\iota : Y \to Y$ be the involution induced by dualizing rank $1$ sheaves on fibers, uniqueness of the normalized Poincar\'e sheaf \cite[\S 1.2]{HR} and $T_C \simeq \OO_C(2)$ yield
\[
 \Psi(F) \simeq \iota^* U(F) \otimes \OO_Y(2f).
\]

In \cite[Proposition~3.2]{Yos22} the Mukai vector of a sheaf $A$ on $Y$ is $v(A) := \ch(A)(1 + \rho/2) = \ch(A) + \frac{1}{2}\rk(A)\rho$, where $\rho \in H^4(Y,\QQ)$ is the class of a point, the relatively ample divisor is $e + f/2$, and we choose the twisting parameter $K_Y/2 = -f/2$. Since $f^2 = 0$, we have $e^{-f/2} = 1 - f/2$, so
\[
 e^{-f/2} f = f, \qquad
 v(F) = e^{-f/2}\bigl(\beta_Y + \chi(F)\rho\bigr), \qquad
 \chi(F) = \int_Y \ch_2(F) - \frac{1}{2} K_Y\cdot\beta_Y = 1 > 0.
\]
We use Yoshioka's primitive fiber vector $v_0=f$. It satisfies $v_0=e^{-f/2}f$. Since the fibers are integral, degree-zero rank-one torsion-free sheaves on them are stable, and the normalized family $\mathscr P$ makes the relative compactified Jacobian a fine moduli space, as required in \cite[\S2.1]{Yos22}. The induced Gieseker twist on the source is $(K_Y/2) - (K_Y/2) = 0$, and every semistable sheaf on the source is stable by \eqref{blow:stability}. Let $\Psi_*$ be the induced map on Mukai vectors. The cohomological transform \cite[\S2.3]{LoMartinez} gives $\Psi_*(f)=-\rho$, $c_1(\Psi_*(\rho))=f$, and $c_1(\Psi(\OO_Y))=-e$. Here $c_1$ on a vector denotes its degree-two component. Since $v(\OO_Y) = 1 + \rho/2$, the target polarization of \cite[(2.1)]{Yos22}, which uses $\Psi[1]$ acting by $-\Psi_*$, is
\[
 -c_1\bigl(\Psi_*(e^{-f/2})\bigr) + \bigl(N - \tfrac{1}{2}\bigr)f
 = e + \tfrac{1}{2} f + \bigl(N - \tfrac{1}{2}\bigr)f = J_N.
\]
Finally, a rational twist $\theta$ shifts the $J_N$-slope of every positive-rank sheaf by the constant $-\theta\cdot J_N$, and
\[
 c_1(\Psi(F))\cdot J_N = (1 - w) + 2w = 1 + w, \qquad \gcd(1 + w, w) = 1.
\]
Hence twisted Gieseker semistability is equivalent to $J_N$-slope stability. Since $\iota^*$ preserves $J_N$ and twisting by $\OO_Y(2f)$ preserves slope stability, Yoshioka's isomorphism induces the claimed isomorphism for $U$.
\end{proof}

\subsection{The vanishing statement on the elliptic surface}\label{sec:hecke}

Let $p : Y \to X$ be the blowup of Section~\ref{sec:blowups}, with $H_X := -K_X$ and $f = p^* H_X - e = -K_Y$. For a torsion-free sheaf $E$ on $Z \in \{X, Y\}$, we record its numerical class by its Chern character
\[
 \gamma(E) = \bigl(r_\gamma, c_1(\gamma), k_\gamma\bigr)
 := \Bigl(\rk E,\; c_1(E),\; \int_Z \ch_2(E)\Bigr).
\]
On $Y$ the last component of Yoshioka's Mukai vector $v(E)$ is $k_\gamma+r_\gamma/2$. The blowup formula below uses $k_\gamma$. For a class $\gamma$ with $r_\gamma > 0$ and an ample polarization $J$ on $Y$, let $M_J(\gamma)$ be the coarse moduli space of $J$-Gieseker semistable torsion-free sheaves of class $\gamma$.

\begin{thm}\label{thm:positive-elliptic}
Let $J$ be an ample polarization on $Y$ such that every $J$-Gieseker semistable sheaf of class $\gamma$ is stable. Let $n > 1$ be an integer such that
\[
 n \mid r_\gamma, \qquad n \mid f\cdot c_1(\gamma), \qquad n \nmid e\cdot c_1(\gamma).
\]
Then $E_{s_0}\bigl(M_J(\gamma)\bigr) = 0$ whenever $s_0^2$ is a primitive $n$-th root of unity. In particular, if $r_\gamma = w$, $f\cdot c_1(\gamma) = 0$, and $e\cdot c_1(\gamma) \equiv 1 \pmod{w}$, then the vanishing holds for every divisor $n > 1$ of $w$.
\end{thm}

\subsection{Poles in the series for semistable sheaves on \texorpdfstring{$X$}{X}}

We use Mozgovoy's generating series for the Hodge--Deligne polynomials of moduli stacks of slope-semistable torsion-free sheaves on $Z \in \{X,Y\}$ \cite[Remark~2.4 and (34)--(36)]{Moz}. For earlier calculations on rational and elliptic surfaces, see G\"ottsche \cite[Theorem~7.3]{Gottsche}, Yoshioka \cite{YosEll} and Klemm--Manschot--Wotschke \cite[\S 6]{KMW}. For $L$ ample (or the pullback of an ample class to $Y$) and a positive-rank class $\gamma$, let $\mathfrak{M}^\mu_L(\gamma)$ be the stack of torsion-free sheaves of class $\gamma$ whose subsheaves of intermediate rank have $L$-slope at most $\mu_L(\gamma) := (L\cdot c_1(\gamma))/r_\gamma$. In the quantum torus with formal monomials $x^\gamma$ ($x^0 = 1$), we set for each slope $\lambda$:
\begin{align*}
 A^\mu_{Z,L,\lambda} &:= 1 + \sum_{\mu_L(\gamma) = \lambda}
  s^{\chi_Z(\gamma,\gamma)} E_s\bigl(\mathfrak{M}^\mu_L(\gamma)\bigr)\, x^\gamma, \\
 x^\alpha x^\delta &= s^{\langle\alpha,\delta\rangle_Z} x^{\alpha+\delta}, \qquad
 \langle\alpha,\delta\rangle_Z = K_Z \cdot \bigl(r_\delta c_1(\alpha) - r_\alpha c_1(\delta)\bigr).
\end{align*}
For a series $A$ of this form, positive rank bounds the powers in its ordinary logarithm. For $r_\gamma>0$ one has
\[
 [x^\gamma]\log A = [x^\gamma] \sum_{j=1}^{r_\gamma} \frac{(-1)^{j-1}}{j} (A - 1)^j.
\]
The finiteness of the contributing decompositions follows from the discriminant bound in the proof of Lemma~\ref{lem:wall-orders}.

We now choose a generic polarization on $X$. Let $J_X$ be a real ample class on $X$ whose intersection with every numerically nonzero integral divisor class is nonzero \cite[Remark~2.1]{MM} (for any fixed class, \cite[Lemma~2.2]{YosBl} allows a rational ample approximation in the same chamber). Then
\[
 \mu_{J_X}(\alpha) = \mu_{J_X}(\delta)
 \quad\Longrightarrow\quad
 \frac{c_1(\alpha)}{r_\alpha} = \frac{c_1(\delta)}{r_\delta}
 \quad\Longrightarrow\quad
 \langle\alpha,\delta\rangle_X = 0,
\]
so multiplication in $A^\mu_{X,J_X,\lambda}$ is commutative. Let $\zeta$ be a primitive $n$-th root of unity ($n > 1$) and let $s_0 \in \CC^*$ satisfy $s_0^2 = \zeta$.

\begin{lem}\label{lem:frame-pole-bound}
Every coefficient $[x^\gamma]\log A^\mu_{X,J_X,\lambda}$ has at most a simple pole at $s_0$. Moreover, if $\ord_{s_0}[x^\gamma]\log A^\mu_{X,J_X,\lambda} = -1$, then
\begin{equation}\label{eq:necessary-pole}
 n \mid r_\gamma, \qquad n \mid H_X \cdot c_1(\gamma).
\end{equation}
\end{lem}

\begin{proof}
Since $J_X$ is generic and $J_X \cdot K_X < 0$, Manschot and Mozgovoy's multiple-cover and intersection cohomology formulas \cite[Theorem~1.1, Theorem~4.1, and (4.7)--(4.9)]{MM} yield
\[
 [x^\gamma]\log A^\mu_{X,J_X,\lambda}
 \in \sum_{\substack{d \ge 1,\; \alpha \in K_{\rm num}(X) \\ d\alpha = \gamma}}
 \frac{1}{d(s^{-d} - s^d)}\, \QQ[s, s^{-1}],
\]
where replacing $(-s)^{\chi_X(\gamma,\gamma)}$ by $s^{\chi_X(\gamma,\gamma)}$ only changes each coefficient by a sign because $\chi_X$ is symmetric at fixed slope. A denominator vanishes at $s_0$ if and only if $n \mid d$, with a simple zero, in which case $r_\gamma = d r_\alpha$ and $H_X\cdot c_1(\gamma) = d(H_X\cdot c_1(\alpha))$, giving \eqref{eq:necessary-pole}.
\end{proof}

\subsection{The blowup formula and cyclic permutation}

Next, we pass from $X$ to the rational elliptic surface $Y$ via the blowup formula. Elementary Hecke modifications along $i : e \hookrightarrow Y$ take the form
\[
 0 \longrightarrow V' \longrightarrow V \longrightarrow i_*\OO_e(j) \longrightarrow 0,
 \qquad c_1(V') = c_1(V) - e
\]
with $j\in\ZZ$. Nakajima--Yoshioka describe extensions by $\OO_e(-1)$ in their wall-crossing \cite[Proposition~1.9 and \S 3]{NY}. For the universal rank-two factors, see Li--Qin \cite[\S 1]{LiQin}. Set $J_0 := p^* J_X$. In arbitrary rank $r$, Mozgovoy's blowup formula \cite[Corollary~7.7]{Moz} (derived from \cite[Proposition~3.4]{YosBl}) maps $A^\mu_{X,J_X,\lambda}$ to $A^\mu_{Y,J_0,\lambda}$ via the substitution
\[
 1 \longmapsto 1, \qquad
 x^{(r, c_X, k)} \longmapsto \sum_{m \in \ZZ,\; u \in \frac{1}{2}\ZZ_{\ge 0}}
 [z^m T^u] B_r(z, T)\, x^{(r,\, p^* c_X + m e,\, k - u)},
\]
where the exceptional factor is
\begin{equation}\label{eq:exceptional-sum}
 B_r(z, T) := \prod_{j \ge 1} (1 - T^j)^{-r}
 \sum_{\mathbf{a} \in \ZZ^r} s^{\ell(\mathbf{a})} z^{\sum_i a_i} T^{\sum_i a_i^2 / 2},
 \qquad \ell(\mathbf{a}) := \sum_{1 \le i < j \le r} (a_i - a_j).
\end{equation}
Since $J_0 \cdot e = 0$, the slope $\lambda$ is unchanged; for each $u$ only finitely many tuples $\mathbf{a} = (a_1,\ldots,a_r)$ occur, and the infinite product is independent of $s$.

\begin{lem}\label{lem:blowup-product-cycle}
The blowup substitution is multiplicative, hence carries $\log A^\mu_{X,J_X,\lambda}$ to $\log A^\mu_{Y,J_0,\lambda}$. Moreover, if $n \mid r$ and $n \nmid m$, then $[z^m T^u] B_r\big|_{s = s_0} = 0$ for every $u$.
\end{lem}

\begin{proof}
Let $\alpha, \delta \in K_{\rm num}(X)$ have ranks $r_1, r_2$, and let $\mathbf{a} \in \ZZ^{r_1}$, $\mathbf{b} \in \ZZ^{r_2}$ have sums $m_{\mathbf{a}}, m_{\mathbf{b}}$. For the lifted classes $\widehat{\alpha}, \widehat{\delta}$ on $Y$ with first Chern classes $p^* c_1(\alpha) + m_{\mathbf{a}} e$ and $p^* c_1(\delta) + m_{\mathbf{b}} e$, concatenation $(\mathbf{b}, \mathbf{a}) \in \ZZ^{r_1 + r_2}$ satisfies
\[
 \ell(\mathbf{b}, \mathbf{a}) - \ell(\mathbf{b}) - \ell(\mathbf{a})
 = r_1 m_{\mathbf{b}} - r_2 m_{\mathbf{a}}
 = \langle \widehat{\alpha}, \widehat{\delta} \rangle_Y - \langle \alpha, \delta \rangle_X,
\]
using $K_Y = p^* K_X + e$ and $e^2 = -1$. Since the $T$-exponents add, $(1 - T^j)^{-r_1}(1 - T^j)^{-r_2} = (1 - T^j)^{-r_1 - r_2}$, and $(\mathbf{b},\mathbf{a})$ uniquely determines $(\mathbf{a},\mathbf{b})$, the substitution preserves multiplication and hence the ordinary logarithm.

On the other hand, for the cyclic shift $\tau\mathbf{a} := (a_2, \ldots, a_r, a_1)$ of $\mathbf{a} \in \ZZ^r$ with $\sum_i a_i = m$, we have
\[
 \ell(\tau\mathbf{a}) - \ell(\mathbf{a}) = 2(m - r a_1)
 \quad\Longrightarrow\quad
 \frac{s_0^{\ell(\tau\mathbf{a})}}{s_0^{\ell(\mathbf{a})}} = \zeta^{m - r a_1} = \zeta^m
\]
since $n \mid r$. Because $\tau$ preserves $\sum_i a_i$ and $\sum_i a_i^2$, the total weight of tuples with fixed $(m, u)$ equals $\zeta^m$ times itself and therefore vanishes whenever $n \nmid m$.
\end{proof}

\begin{rem}
Equivalently, for $d=\gcd(r,m)$, the exceptional coefficient in \eqref{eq:exceptional-sum} satisfies
\[
 \frac{[r]_q}{[d]_q}\ \bigm|\ [z^mT^u]B_r(z,T)\qquad\text{in }\ZZ[s,s^{-1}],\qquad q=s^2.
\]
Indeed, the roots of the displayed divisor in $q$ are precisely the $r$-th roots $\zeta$ with $\zeta^m\ne1$. They are simple, as are their lifts under $s\mapsto s^2$, and the divisor is monic in $s$. For $V = U(F)$ in Proposition~\ref{prop:FM-fiber-chamber}, we have $r = w$ and $m = -e\cdot c_1(V) = w - 1$, so $s_0^{\ell(\tau\mathbf{a})} = \zeta^{-1} s_0^{\ell(\mathbf{a})}$ for every nontrivial $w$-th root of unity $\zeta$.
\end{rem}

\subsection{Vanishing after a change of polarization}

Now we propagate the order bounds along the segment from $J_0 = p^* J_X$ to any ample polarization $J$ on $Y$. For $c_1(\gamma) = p^* c_X + m e$, equation \eqref{eq:Yintersections} gives
\begin{equation}\label{eq:m-and-HX}
 m = -e \cdot c_1(\gamma), \qquad
 H_X \cdot c_X = f \cdot c_1(\gamma) + e \cdot c_1(\gamma).
\end{equation}
For an ample real class $J$ on $Y$ we use the rank-normalized Hilbert polynomial
\[
 P_E(j)=\frac{J^2}{2}j^2+
   \left(\mu_J(E)-\frac{J\cdot K_Y}{2}\right)j+\frac{\chi(E)}{\rk E}.
\]
For integral $J$ this is $\chi(E\otimes\OO_Y(jJ))/\rk E$. The corresponding series $A_P$ uses the same stack weights and counts $J$-Gieseker-semistable sheaves of fixed reduced Hilbert polynomial $P$. For each fixed numerical class, an ample rational class can be chosen on the same walls and on the same sides of the other relevant walls, by the finiteness argument below.

\begin{lem}\label{lem:wall-orders}
Let $L = J_0$ or let $L$ be any ample class on $Y$. For $\lambda = \mu_L(\gamma)$, one has
\begin{equation}\label{eq:hecke-order-bound}
 \ord_{s_0}[x^\gamma]\log A^\mu_{Y,L,\lambda} \ge \omega_n(\gamma) :=
 \begin{cases}
  -1, & n \mid r_\gamma,\quad n \mid f\cdot c_1(\gamma),\quad n \mid e\cdot c_1(\gamma), \\
   1, & n \mid r_\gamma,\quad n \mid f\cdot c_1(\gamma),\quad n \nmid e\cdot c_1(\gamma), \\
   0, & \text{otherwise}.
 \end{cases}
\end{equation}
The same bound holds for $[x^\gamma]\log A_P$ for every ample $J$ on $Y$.
\end{lem}

\begin{proof}
We first verify the bound at $L = J_0$, where Lemma~\ref{lem:blowup-product-cycle} yields
\[
 [x^{(r, p^* c_X + m e, k)}]\log A^\mu_{Y,J_0,\lambda}
 = \sum_u [z^m T^u] B_r \cdot [x^{(r, c_X, k + u)}]\log A^\mu_{X,J_X,\lambda}.
\]
Any nonzero term on $X$ corresponds to an ordered list of $J_X$-slope semistable sheaves of the same slope whose direct sum has class $(r, c_X, k + u)$; Bogomolov's inequality and Cauchy--Schwarz in \eqref{eq:exceptional-sum} therefore force
\[
 \frac{m^2}{2r} \le u \le \frac{c_X^2}{2r} - k,
\]
so the sum is finite. By Lemma~\ref{lem:frame-pole-bound} and Lemma~\ref{lem:blowup-product-cycle}:
\begin{itemize}
\item A pole from $X$ has order at most $1$ and requires $n \mid r$ and $n \mid H_X \cdot c_X$. If $n \nmid m$, then $[z^m T^u] B_r|_{s_0} = 0$ cancels this pole; if $n \mid m$, then \eqref{eq:m-and-HX} gives $n \mid f\cdot c_1(\gamma)$ and $n \mid e\cdot c_1(\gamma)$, which is the first case of \eqref{eq:hecke-order-bound}.
\item In the second case of \eqref{eq:hecke-order-bound}, \eqref{eq:m-and-HX} gives $H_X\cdot c_X \equiv e\cdot c_1(\gamma) \not\equiv 0 \pmod{n}$, so every factor from $X$ is regular at $s_0$, while $n \mid r$ and $n \nmid m$ give $[z^m T^u] B_r|_{s_0} = 0$.
\end{itemize}
This establishes \eqref{eq:hecke-order-bound} at $L = J_0$.

Next we verify closure under commutators. For $\alpha, \delta \in K_{\rm num}(Y)$ with $\ord_{s_0} u_\alpha \ge \omega_n(\alpha)$ and $\ord_{s_0} u_\delta \ge \omega_n(\delta)$, we have
\[
 [u_\alpha x^\alpha,\, u_\delta x^\delta]
 = u_\alpha u_\delta (s^\ell - s^{-\ell})\, x^{\alpha + \delta},
 \qquad \ell := \langle\alpha,\delta\rangle_Y
 = r_\alpha\bigl(f\cdot c_1(\delta)\bigr) - r_\delta\bigl(f\cdot c_1(\alpha)\bigr).
\]
If $\omega_n(\alpha) = -1$ (and symmetrically if $\omega_n(\delta) = -1$), then $n \mid r_\alpha, f\cdot c_1(\alpha), e\cdot c_1(\alpha)$, so $n \mid \ell$ and $\omega_n(\alpha + \delta) = \omega_n(\delta)$; the zero of $s^\ell - s^{-\ell}$ cancels the possible simple pole of $u_\alpha$. If $\omega_n(\alpha), \omega_n(\delta) \ge 0$, a zero is needed only when $\omega_n(\alpha + \delta) = 1$, in which case $n \mid r_{\alpha+\delta}, f\cdot c_1(\alpha+\delta) \Longrightarrow n \mid \langle\alpha, \alpha+\delta\rangle_Y = \ell$. Thus $\ord_{s_0}\bigl([x^{\alpha+\delta}][u_\alpha x^\alpha, u_\delta x^\delta]\bigr) \ge \omega_n(\alpha+\delta)$.

Now consider the segment $L_t := (1 - t)J_0 + tJ$ for $0 \le t \le 1$. At a wall $L = L_t$ with $t < 1$, set $L' := J$, and at $L = J$ set $L' := J_0$. For each fixed coefficient, take $\varepsilon>0$ sufficiently small and put $L_\pm=L\pm\varepsilon L'$. Up to positive rescaling these are the adjacent polarizations at an interior wall. At either endpoint $L_+$ lies on the segment up to positive rescaling. Writing $A^\pm_{\lambda,\nu}$ for the $L_\pm$-semistable series restricted to $\mu_L = \lambda$ and $\mu_{L'} = \nu$, Mozgovoy's Harder--Narasimhan formula \cite[Proposition~7.1]{Moz} (which applies since $L_t \cdot K_Y = -L_t\cdot f < 0$ throughout the segment) reads
\[
 \prod_{\nu\text{ increasing}} A^-_{\lambda,\nu}
 = A^\mu_{Y,L,\lambda}
 = \prod_{\nu\text{ decreasing}} A^+_{\lambda,\nu},
\]
with products ordered left to right. At each endpoint we use the right equality. Applying the Baker--Campbell--Hausdorff formula $\log(\exp X_1 \exp X_2) = X_1 + X_2 + \frac{1}{2}[X_1, X_2] + \cdots$, the coefficient of $x^\gamma$ in $\log A^\pm_{\lambda,\mu_{L'}(\gamma)}$ differs from $[x^\gamma]\log A^\mu_{Y,L,\lambda}$ by a finite $\QQ$-linear combination of iterated commutators of strictly smaller rank. Induction on rank therefore gives the bound for the logarithm on the wall from the known side, and then for each factor on the other side. The direction $L'$ also orders all factors whose slopes separate at a simultaneous crossing. At $L = J$, ordering by the constant term of $P_E$ gives the same factorization for Gieseker semistability (since $\Ext^2(E_2, E_1) = 0$ for equal $J$-slope by Serre duality and $J\cdot K_Y < 0$), proving the bound for $\log A_P$.

It remains to verify finiteness of walls and contributing factors on $[J_0, J]$. Bogomolov's inequality holds for slope-semistable torsion-free sheaves throughout $[J_0,J]$, including the big and nef endpoint $J_0$ \cite[Theorem~5.1]{GKP}. Consider a splitting $\gamma=\gamma_1+\gamma_2$ realized by $L$-slope-semistable factors of the same slope, of ranks $r_1,r_2>0$ and total rank $r=r_1+r_2$. Setting $\xi := r_2 c_1(\gamma_1) - r_1 c_1(\gamma_2)$ and $\Delta(\gamma) := c_1(\gamma)^2 - 2 r_\gamma k_\gamma$, we have $L\cdot\xi = 0$ and \cite[Lemmas~2.1--2.2]{YosBl}
\[
 \frac{\Delta(\gamma)}{r}
 = \frac{\Delta(\gamma_1)}{r_1} + \frac{\Delta(\gamma_2)}{r_2} - \frac{\xi^2}{r r_1 r_2}
 \quad\Longrightarrow\quad
 0 \le -\xi^2 \le r_1 r_2 \Delta(\gamma), \quad
 0 \le \Delta(\gamma_i) \le \frac{r_i}{r}\Delta(\gamma).
\]
Since $[J_0, J]$ is compact inside the positive component of $\{L \mid L^2 > 0\}$, the orthogonal hyperplanes $L^\perp$ are uniformly negative definite, leaving only finitely many possibilities for $\xi$ and hence for $\gamma_1, \gamma_2$. Induction on rank yields finiteness of all walls and decompositions.
\end{proof}

\begin{proof}[Proof of Theorem~\ref{thm:positive-elliptic}]
Let $P$ be the reduced Hilbert polynomial of $\gamma$ at $J$. Since every $J$-Gieseker semistable sheaf of class $\gamma$ is stable, $\gamma$ cannot be written as a sum of classes of two or more nonzero semistable sheaves of reduced polynomial $P$. Their direct sum would be strictly semistable. Every stable sheaf has automorphism group $\CC^*$. Hence
\[
 [x^\gamma]\log A_P = [x^\gamma] A_P
 = s^{\chi_Y(\gamma,\gamma)} \frac{E_s\bigl(M_J(\gamma)\bigr)}{s^2 - 1}.
\]
For the second equality, write $\mathfrak M$ for the stable stack over $M=M_J(\gamma)$. In its Quot presentation, the standard representation of $\mathrm{GL}_N$ gives a rank-$N$ vector bundle $W$ on $\mathfrak M$. Scalar automorphisms act with weight one on $W$. Its complement $W^\times$ of the zero section is therefore a Brauer--Severi bundle with fibers $\PP^{N-1}$ over $M$. Its relative anticanonical class restricts to $N$ times the hyperplane class. The rational projective bundle formula gives
\[
 (s^{2N}-1)E_s(\mathfrak M)=E_s(W^\times)=[N]_{s^2}E_s(M).
\]
Since $s_0$ and $s_0^2 - 1$ are nonzero, the second case of \eqref{eq:hecke-order-bound} yields $E_{s_0}(M_J(\gamma)) = 0$.
\end{proof}

\begin{proof}[Second proof of the divisibility in Theorem~\ref{thm:main}]
If $M_\beta=\varnothing$ then $P_\beta=0$, and if $w=1$ then $[w]_q=1$. Assume $M_\beta\ne\varnothing$ and $w>1$. Lemma~\ref{blow} and Proposition~\ref{prop:FM-fiber-chamber} identify $M_\beta$ with $M_{J_N}(\gamma)$ for $N \gg 0$, where $\gamma = \gamma(U(F))$ satisfies
\[
 c_1(\gamma)\cdot J_N = 1 - w, \qquad \gcd(1 - w, w) = 1,
\]
so every $J_N$-Gieseker semistable sheaf of class $\gamma$ is stable. Moreover, for every divisor $n > 1$ of $w$ and $s_0^2$ of order $n$, we have
\[
 \bigl(r_\gamma,\; f\cdot c_1(\gamma),\; e\cdot c_1(\gamma)\bigr)
 = (w, 0, 1 - w) \equiv (0, 0, 1) \pmod{n},
\]
so Theorem~\ref{thm:positive-elliptic} and \eqref{eq:weightP} give $P_\beta(s_0^2) = E_{s_0}(M_{J_N}(\gamma)) = 0$. Thus $P_\beta(q)$ vanishes at every simple root of the monic polynomial $[w]_q$, whence $[w]_q \mid P_\beta(q)$ in $\ZZ[q]$.
\end{proof}

\section{The quotient and the support morphism}\label{sec:conclusion}

\subsection{Coefficients of the quotient}

For $\gcd(w,a)=1$, the divisibility established in Section~\ref{sec:surface} (and independently in Section~\ref{sec:elliptic} when $a=1$) gives $Q_{\beta,a}(q) := P_{\beta,a}(q)/[w]_q \in \ZZ[q]$. Assuming $M_{\beta,a} \ne \varnothing$, it has complex dimension $d_\beta = 1 + \beta^2 = 2g + w - 1$. Poincar\'e duality and hard Lefschetz give a symmetric, unimodal sequence of nonnegative Betti numbers. By Reiner--Stanton--White \cite[Proposition~10.1(iii)]{RSW}, the polynomial quotient by $[w]_q$ therefore has symmetric, nonnegative coefficients. Comparing degrees gives
\[
 \deg Q_{\beta,a} = d_\beta - (w - 1) = 2g, \qquad
 Q_{\beta,a}(q) = q^{2g}\, Q_{\beta,a}(q^{-1}), \qquad
 Q_{\beta,a}(q) \in \ZZ_{\ge 0}[q].
\]
This completes the proofs of Theorem~\ref{thm:main} and Proposition~\ref{surface:coprime}.

Let $b_k=\dim H^k(M_{\beta,a},\QQ)$. Since $q^j[w]_q\equiv[w]_q\pmod{q^w-1}$ for $j\ge0$, comparison of coefficients gives
\[
 \sum_{\substack{j \ge 0 \\ j \equiv i \pmod{w}}} b_{2j}
 = Q_{\beta,a}(1) = \frac{\chi_{\rm top}(M_{\beta,a})}{w},
 \qquad 0 \le i < w.
\]
In particular, $g < 0 \Longrightarrow M_{\beta,a} = \varnothing$, while for $g = 0$ and $M_{\beta,a} \ne \varnothing$ connectedness \cite[Corollary~10]{Mark} gives $Q_{\beta,a}(q) = 1$ (for $a = 1$ and line, conic, or nef and big classes of genus $0$, \cite[Proposition~4.1]{CVGKT} proves $M_\beta \simeq \PP^{w-1}$).

\subsection{Perverse cohomology and Gopakumar--Vafa invariants}

Let $a = 1$, assume $M_\beta \ne \varnothing$, and let $h : M_\beta \to B := |\beta|$ be the support morphism. Pushforward along the zero section identifies $M_\beta$ with the moduli space of compactly supported stable sheaves of class $\beta$ and $\chi = 1$ on $\operatorname{Tot}(K_S)$ \cite[proof of Proposition~3.3]{CVGKT}, extending the plane support argument of Sahin \cite[Lemma~4.24]{Sahin}. Since $M_\beta$ is smooth, the zero function gives a global critical chart with virtual canonical bundle $K_{M_\beta}^{\otimes 2}$, and by \eqref{app:canonical} below its square root $K_{M_\beta}\simeq h^*\OO_B(-w)$ is pulled back from the base. It therefore supplies a Calabi--Yau orientation in the sense of \cite[Definition~A.4]{MT}. With this orientation, \cite[Theorem~6.9]{BB} gives the perverse sheaf of vanishing cycles $\phi_{M_\beta} \simeq \QQ_{M_\beta}[d_\beta]$.

Defining the perverse cohomology sheaves and their hypercohomology on $B$ by
\[
 \mathcal{P}_i := {}^p\!\mathcal{H}^i\bigl(Rh_* \phi_{M_\beta}\bigr), \qquad
 \mathbb{H}^j(B, \mathcal{P}_i) := H^j\bigl(R\Gamma(B, \mathcal{P}_i)\bigr),
\]
the decomposition theorem \cite[Theorem~6.2.5]{BBD} gives
\[
 H^k(M_\beta,\QQ)\simeq
 \bigoplus_{d_\beta+i+j=k}\mathbb H^j(B,\mathcal P_i).
\]
For ample $\beta$, compare the perverse-filtration formula \cite[(2)--(3)]{PSSZ}. Summing over $k$ gives
\begin{equation}\label{perverse}
 \sum_{i,j} s^{d_\beta + i + j} \dim \mathbb{H}^j(B, \mathcal{P}_i)
 = P_\beta(s^2) = [w]_{s^2}\, Q_\beta(s^2).
\end{equation}

Building on Hosono--Saito--Takahashi and Kiem--Li \cite{HST,KL}, Maulik and Toda define the genus-$k$ Gopakumar--Vafa invariants $n_{k,\beta}$ by the identity \cite[Definition~1.1]{MT}
\[
 \sum_{i,j} y^i (-1)^j \dim \mathbb{H}^j(B, \mathcal{P}_i)
 = \sum_{k \ge 0} n_{k,\beta}\, (y^{1/2} + y^{-1/2})^{2k}.
\]
Here $y$ records the perverse degree. For a related calculation with stable pairs, see \cite{Zhao}. Specializing to $y=-1$ recovers Katz's genus $0$ invariant \cite{Katz}, \cite[Lemma~2.6]{MT}, and setting $q = 1$ in \eqref{eq:mainfactor} together with \cite[Proposition~3.3]{CVGKT} gives
\[
 n_{0,\beta} = (-1)^{d_\beta} P_\beta(1) = (-1)^{w-1} w\, Q_\beta(1),
\]
so $Q_\beta(1) = (-1)^{w-1} n_{0,\beta}/w$ is the normalized genus $0$ invariant of \cite[Definition~4.16]{CVGKT}.

For a smooth integral $C\in|\beta|$, a sheaf with support divisor $C$ is a line bundle on $C$ pushed forward to $S$. Its Euler characteristic is one, so its degree is $g$. Hence
\[
 h^{-1}(C)=\Pic^g(C),\qquad
 \sum_{k\ge0} s^k\dim H^k\bigl(h^{-1}(C),\QQ\bigr)=(1+s)^{2g}.
\]
This last polynomial is nonzero whenever $s^2$ is a nontrivial $w$th root of unity. Equation~\eqref{perverse} concerns the hypercohomology on $|\beta|$.

\subsection{Two examples}

\begin{example}
On $S = \PP^2$ with line class $L$ and $\beta = 3L$, we have $w = 9$ and $g = 1$. Le Potier identified $M_{3L}$ with the universal plane cubic \cite{LePotier}, a $\PP^8$-bundle over $\PP^2$:
\[
 M_{3L} \simeq \bigl\{(x, C) \in \PP^2 \times |3L| \mid x \in C\bigr\}.
\]
In particular,
\[
 P_{3L}(q) = [9]_q (1 + q + q^2), \qquad n_{0,3L} = 27.
\]
\end{example}

\begin{example}
On $S = \PP^1 \times \PP^1$ with $\beta = c_1(\OO_S(3,3))$, we have $w = 12$ and $g = 4$. Factoring Maican's stable pair computation \cite[Theorem~1.1]{Maican} gives
\[
 \begin{aligned}
 P_{(3,3)}(q) &= [12]_q\, Q_{(3,3)}(q),\\
 Q_{(3,3)}(q) &= 1+2q+7q^2+12q^3+19q^4+12q^5+7q^6+2q^7+q^8 .
 \end{aligned}
\]
\end{example}

\appendix

\section{Extensions by an anticanonical curve}\label{app:extension}

Put $H=-K_S$, fix a smooth curve $i:E\hookrightarrow S$ in $|H|$, and write $A=i_*\OO_E$. Assume $w=H\cdot\beta>1$. Consider first a line bundle $F$ on a smooth curve $C$ of class $\beta$, viewed as a sheaf on $S$, with $C$ transverse to $E$. At each of the $w$ points of $C\cap E$ there is one local extension parameter. Indeed, if $x=0$ is a local equation for $C$, resolving $\OO_C$ by multiplication by $x$ gives
\[
 \mathcal{E}\!xt^1_S(F,A)_p\simeq \OO_{E,p}/(x)\simeq\CC
 \qquad (p\in C\cap E),
\]
after trivializing $F$ at $p$. The sheaf $\mathcal{H}\!om_S(F,A)$ vanishes, so a global extension amounts to choosing one parameter at each intersection point. A nonzero choice up to common scalar gives a point of $\PP^{w-1}$.

For an arbitrary stable sheaf $F\in M_\beta$ the support can be singular or even contain $E$. The proposition below shows that $\dim\Ext^1_S(F,A)=w$ for every such $F$. Let $\mathcal E$ parametrize nonsplit sequences
\[
 0\longrightarrow A\longrightarrow G\longrightarrow F\longrightarrow0
\]
up to isomorphism of all three terms. Fixing $F$ counts the ways to adjoin $E$. Fixing $G$ instead counts the copies of $A$ one can remove to recover a sheaf of class $\beta$. Since $\chi(A)=0$, both $F$ and $G$ have Euler characteristic one. Comparing these counts transfers the divisibility theorem to strata in $M_{\beta-K_S}$. For the analogous stratification by the number of sections, see \cite[Lemma~5.1]{CCpairs}, \cite[Proposition~3.17]{CVGKT}.

\begin{prop}\label{app:ext-bundle}
Every middle term $G$ is stable with $c_1(G) = \beta + H$ and $\chi(G) = 1$. The two forgetful morphisms and their fibers are
\[
\begin{array}{lll}
 \mathcal{E} \to M_\beta, & (A \subset G) \mapsto G/A, &
  \text{fiber } \PP\bigl(\Ext^1_S(F, A)\bigr) \simeq \PP^{w-1}, \\
 \mathcal{E} \to M_{\beta+H}, & (A \subset G) \mapsto G, &
  \text{fiber } \PP\bigl(\Hom_S(A, G)\bigr).
\end{array}
\]
The first morphism is a $\PP^{w-1}$-bundle. Setting $M_k := \{G \in M_{\beta+H} \mid \dim\Hom_S(A, G) = k\}$, one obtains
\begin{equation}\label{app:bn}
 \sum_{k \ge 1} [k]_q\, E_s(M_k) = [w]_q\, P_\beta(q) = [w]_q^2\, Q_\beta(q).
\end{equation}
\end{prop}

\begin{proof}
With respect to $H$, the stable sheaves $F$, $A$, and $F(K_S) = F(-H)$ have slopes
\[
 \mu_H(F) = \frac{1}{w}, \qquad \mu_H(A) = 0, \qquad
 \mu_H\bigl(F(K_S)\bigr) = \frac{1 - w}{w} = \frac{1}{w} - 1 < 0.
\]
Stability, Serre duality, and Riemann--Roch therefore give
\[
 \Hom_S(F, A) = \Ext^2_S(F, A) = 0, \qquad
 \chi_S(F, A) = -\beta\cdot E = -w \quad\Longrightarrow\quad \dim\Ext^1_S(F, A) = w.
\]
Since $\chi(F) = 1$, there exists a universal sheaf on $S \times M_\beta$ \cite[Theorem~4.6.5]{HL}, and cohomology and base change identify $\mathcal{E} \to M_\beta$ with the projectivization of the relative $\Ext^1$ bundle.

The extension $G$ of pure one-dimensional sheaves is pure. For $0 \ne A' \subsetneq A$, we have $\chi(A') = -\length(A/A') < 0$, while every proper subsheaf of $F$ has $\chi \le 0$ by \eqref{blow:stability}. If $G' \subseteq G$ has $\chi(G') \ge 1$, then $G' \twoheadrightarrow F$ and $G' \cap A$ equals $0$ or $A$. Since the extension is nonsplit, $G' \cap A = A$, hence $G' = G$. Thus $G \in M_{\beta+H}$.

Conversely, for $G \in M_{\beta+H}$, any nonzero map $A \to G$ is injective by purity and integrality of $E$. Any nonzero subsheaf of $G/A$ of finite length, or any proper subsheaf of $G/A$ with $\chi \ge 1$, would pull back to a proper subsheaf of $G$ with $\chi \ge 1$, contradicting \eqref{blow:stability}. Hence $G/A \in M_\beta$, and stability of $G$ excludes a splitting. After stratification of each $M_k$, cohomology and base change give a rank-$k$ relative $\Hom$ bundle. Its projective bundle parametrizes lines of maps $A\to G$. The universal map is injective on each fiber, so its cokernel is flat over that projective bundle. Additivity of $E_s$ and the projective bundle formula give the first equality in \eqref{app:bn}, and Theorem~\ref{thm:main} yields the second.
\end{proof}

\section{A hyperplane of the support linear system}\label{app:hyperplane}

Let $h:M_\beta\to B:=|\beta|$ send a sheaf to its support divisor and let $M_\Lambda=h^{-1}(\Lambda)$ for a general hyperplane $\Lambda\subset B$. The plane cubic example in Section~\ref{sec:conclusion} illustrates what a hyperplane can measure. Cubics through a fixed point $x$ form a hyperplane $\PP^8$ in $|3L|=\PP^9$. As $x$ varies, these hyperplanes form a two-dimensional family. A general $\Lambda$ therefore cuts each of them in $\PP^7$. Projecting to $x\in\PP^2$ gives projective bundles in both cases, so with $q=s^2$ and $P_{\PP^2}(q)=1+q+q^2$,
\[
 P_{3L}(q)=[9]_q P_{\PP^2}(q),\qquad
 E_s(M_\Lambda)=[8]_q P_{\PP^2}(q).
\]
Subtract $q$ times the second polynomial from the first. Since $[9]_q-q[8]_q=1$, what remains is precisely the contribution of the base, $Q_{3L}=P_{\PP^2}$.

For a nef and big class $\beta$, put $g=p_a(\beta)$ and assume $w>1$. A general sheaf on a smooth support $C$ is a line bundle of degree $g$, with a unique effective divisor $Z$ of length $g$. Fixing $Z$ now plays the role of fixing $x$: the curves containing a general $Z$ form $\PP^{w-1}$. This construction gives a birational model of $M_\beta$. To carry the hyperplane calculation from this model to $M_\beta$, we compute $K_{M_\beta}$ and apply Batyrev's change of variables formula. The only additional contribution comes from fibers of the model contained entirely in $\Lambda$. This imposes $w$ conditions on a base of dimension $2g$. When $2g<w$, the resulting formula is
\[
 E_s(M_\Lambda)=[w-1]_q Q_\beta(q),\qquad
 Q_\beta(q)=P_\beta(q)-qE_s(M_\Lambda).
\]
When $2g=w$, each of the finitely many contained fibers adds $q^w$ to the second formula. The final calculation expresses the hyperplane term using the restrictions of the perverse cohomology sheaves of $h$.

\subsection*{The canonical bundle and the Abel map}

For every nonempty $M_\beta$, we have
\begin{equation}\label{app:canonical}
 K_{M_\beta} \simeq h^*\OO_B(-w).
\end{equation}
For earlier cases see Yuan \cite[Proposition~4.2.11 and Remark~4.2.12]{YuanDet} and, for plane curves, Woolf \cite[Lemma~3.1]{Woolf}. When $|\beta|$ contains a smooth integral curve, Yuan also proves the formula over the integral-curve locus and extends it under a codimension-two hypothesis \cite[Proposition~2.2]{YuanHC}. Indeed, let $\mathcal{F}$ be a universal sheaf on $S \times M_\beta$, let $p : S \times M_\beta \to M_\beta$ be the projection, and let $\xi := c_1(\OO_B(1))$. The determinant of a local square presentation of $\mathcal F$ cuts out the pullback of the universal support divisor. Hence $c_1(\mathcal{F}) = \beta + h^*\xi$ (pullbacks understood), so $\ch(R\mathcal{H}\!om(\mathcal{F}, \mathcal{F})) = \ch(\mathcal{F})^\vee \ch(\mathcal{F})$ has $\ch_0 = \ch_1 = \ch_3 = 0$ and $\ch_2 = -c_1(\mathcal{F})^2$. Since $\operatorname{End}(\mathcal{F}_t) = \CC$ and $\Ext^2(\mathcal{F}_t, \mathcal{F}_t) = 0$, Grothendieck--Riemann--Roch yields
\[
 c_1(T_{M_\beta})
 = \frac{1}{2}\, p_*\bigl(c_1(\mathcal{F})^2 c_1(T_S)\bigr)
 = \frac{1}{2}\, p_*\bigl((\beta + h^*\xi)^2 H\bigr)
 = w\, h^*\xi.
\]
By \cite[Theorem~1]{Mark}, $H^2(M_\beta, \ZZ)$ is torsion-free and $H^1(M_\beta, \OO_{M_\beta}) = 0$, so $c_1$ determines the line bundle and \eqref{app:canonical} follows.

We now turn to the Abel map. Assume that $\beta$ is nef and big and $w > 1$. Setting $V := H^0(S, \OO_S(\beta))$, Di Rocco's criterion and Knutsen's vanishing give base point freeness of $|\beta|$ and $\dim V = w + g$ \cite[Lemmas~2.7--2.8]{CVGKT}, so a general member $C \in B = \PP(V)$ is smooth and integral. Let $S^{[g]}$ be the Hilbert scheme of subschemes of length $g$ on $S$ (compare \cite[Proposition~B.8]{PTpairs}, \cite[Proposition~3.16(ii)]{CVGKT}, \cite[Lemma~2.3]{CCpairs}), and define
\[
 U := \bigl\{Z \in S^{[g]} \mid V \longrightarrow H^0(Z, \OO_Z(\beta)) \text{ is surjective}\bigr\}.
\]
For $Z \in U$, the curves in $B$ containing $Z$ form $\PP(H^0(S,I_Z(\beta)))\simeq\PP^{w-1}$, where $I_Z$ is the ideal sheaf of $Z$ and $I_Z(\beta):=I_Z\otimes\OO_S(\beta)$. On a smooth integral curve $C\in B$, the image of $V$ has dimension $w+g-1\ge g$. Each successive general point cuts the space of remaining sections by one, since a nonzero section on $C$ has only finitely many zeros. Thus a general effective divisor $Z$ of degree $g$ on $C$ belongs to $U$. The Abel map
\[
 C^{(g)} \longrightarrow h^{-1}(C) = \Pic^g(C), \qquad Z \longmapsto \OO_C(Z),
\]
from the $g$th symmetric power is birational by Jacobi inversion. The nonempty open set $U$ is dense in the irreducible Hilbert scheme $S^{[g]}$. Over the smooth-curve locus the relative Abel map is birational on the generic fiber. It therefore identifies the incidence $\PP^{w-1}$-bundle over $U$ birationally over $B$ with the smooth connected $M_\beta$ \cite[Corollary~10]{Mark}.

\subsection*{The hyperplane calculation}

Using the birational model above, we now compute the hyperplane section $M_\Lambda$. Let $T$ be a smooth projective resolution of the closure of the graph of $Z\mapsto H^0(S,I_Z(\beta))$ in $S^{[g]}\times\Gr(w,V)$. Then $\dim T=2g$. Pulling back the tautological subbundle gives a rank $w$ subbundle $W \subset V \otimes \OO_T$. Let $\pi : P := \PP_T(W) \to T$ be the projection and $h_P : P \to B = \PP(V)$ the induced morphism. Then
\[
 h_P^*\OO_B(1) \simeq \OO_P(1), \qquad
 K_P \otimes h_P^*\OO_B(w) \simeq \pi^*\bigl(K_T \otimes \det W^\vee\bigr).
\]
Via the birational map $P \dashrightarrow M_\beta$ over $B$, a trivialization of $K_{M_\beta} \otimes h^*\OO_B(w)$ pulls back to a regular section of $K_P \otimes h_P^*\OO_B(w)$ in codimension $1$ and hence everywhere by normality. Since $\pi_*\OO_P = \OO_T$, its zero divisor is $\pi^* D$ for an effective divisor $D$ on $T$, so on a common resolution $a : L \to M_\beta$, $b : L \to P$ over $B$, the canonical divisors determined by the same rational top form satisfy
\[
 a^* K_{M_\beta} = b^*(K_P - \pi^* D).
\]

Let $\mu:T'\to T$ be a log resolution of $(T,D)$. Write $D_1,\ldots,D_m$ for the strict transforms of the components of $D$ and the exceptional prime divisors of $\mu$. They have simple normal crossings. Define $d_i$ by
\[
 K_{T'} - \mu^*(K_T - D) = \sum_{i=1}^m d_i D_i.
\]
Both $K_{T'}-\mu^*K_T$ and $\mu^*D$ are effective, so $d_i\ge0$. For each $I \subseteq \{1, \ldots, m\}$, define the stratum
\[
 D_I^\circ := \Bigl(\bigcap_{i \in I} D_i\Bigr) \Big\backslash \bigcup_{j \notin I} D_j,
 \qquad D_\varnothing^\circ := T' \Big\backslash \bigcup_{i=1}^m D_i.
\]
Meanwhile, for a general hyperplane $\Lambda = \PP(\ker\ell) \subset B$ ($0 \ne \ell \in V^\vee$), let $Z_\Lambda \subseteq T'$ be the zero scheme of $\ell|_{\mu^* W} \in H^0(T', (\mu^* W)^\vee)$ (so $x \in Z_\Lambda$ if and only if $\PP((\mu^* W)_x)$ maps into $\Lambda$), and set
\[
 R_\Lambda(s) := \sum_{I \subseteq \{1,\ldots,m\}} E_s(Z_\Lambda \cap D_I^\circ)
 \prod_{i \in I} \frac{1}{[d_i + 1]_q}.
\]

\begin{prop}\label{app:hyp-prop}
For a general hyperplane $\Lambda \subset B$,
\begin{equation}\label{app:quot-hyp}
 Q_\beta(q) = P_\beta(q) - q\, E_s(M_\Lambda) + q^w R_\Lambda(s).
\end{equation}
For $2g\le w$ the polynomial of the hyperplane section is
\[
 E_s(M_\Lambda)=[w-1]_q Q_\beta(q)+
 \begin{cases}
 0 & (2g<w),\\
 q^{w-1}\# Z_\Lambda & (2g=w).
 \end{cases}
\]
Here $Z_\Lambda$ is empty in the first case and finite and reduced in the second.
\end{prop}

\begin{proof}
By Batyrev's stringy $E$-function formula \cite[Definition~3.7 and Theorems~3.5--3.6, 3.8]{Bat},
\[
 E_{\rm st}(T, -D; s, s)
 = \sum_{I \subseteq \{1,\ldots,m\}} E_s(D_I^\circ) \prod_{i \in I} \frac{1}{[d_i + 1]_q}.
\]
Since $a^* K_{M_\beta} = b^*(K_P - \pi^* D)$ and all $d_i \ge 0$, Batyrev's change of variables formula identifies $E_s(M_\beta)$ with $E_{\rm st}(P, -\pi^* D; s, s)$. Over $T'$, all discrepancy divisors on $\PP_{T'}(\mu^* W)$ are pulled back from $T'$, so the projective bundle formula on each stratum gives
\[
 P_\beta(q) = [w]_q\, E_{\rm st}(T, -D; s, s).
\]
On the other hand, for general $\Lambda$, Bertini's theorem ensures that the pullbacks of $\Lambda$ are smooth and transverse to all discrepancy strata on the smooth models and their common resolution, so adjunction preserves the discrepancies. Since the restricted incidence fiber is $\PP^{w-2}$ off $Z_\Lambda$ and $\PP^{w-1}$ on $Z_\Lambda$, we obtain
\[
 E_s(M_\Lambda) = [w - 1]_q\, E_{\rm st}(T, -D; s, s) + q^{w-1} R_\Lambda(s).
\]
Substituting $E_{\rm st}(T, -D; s, s) = Q_\beta(q)$ and using $[w]_q - q[w - 1]_q = 1$ yields \eqref{app:quot-hyp}.

Finally, $(\mu^* W)^\vee$ is globally generated by $V^\vee$, so the zero locus $Z_\Lambda$ of a general section is empty or smooth of codimension $w$ on $T'$ and on every stratum $D_I^\circ$. Since $\dim T' = 2g$, we have $Z_\Lambda = \varnothing$ when $2g < w$, whereas for $2g = w$ the locus $Z_\Lambda$ is reduced, finite, and disjoint from $\bigcup_i D_i$.
\end{proof}

\subsection*{Restriction of the perverse cohomology sheaves}

To evaluate the term $E_s(M_\Lambda)$ from the original support map, restrict its perverse cohomology sheaves to $\Lambda$. With $d_\beta = \dim M_\beta$ and $\mathcal{P}_i = {}^p\!\mathcal{H}^i(Rh_* \QQ_{M_\beta}[d_\beta])$ as in \eqref{perverse}, let $\Lambda \subset B$ be transverse to a Whitney stratification for which all $\mathcal{P}_i$ are constructible. For the inclusion $j : \Lambda \hookrightarrow B$ and restricted support map $h_\Lambda : M_\Lambda \to \Lambda$, the functor $j^*[-1]$ preserves perverse sheaves constructible for this stratification \cite[proof of Lemma~5.3.1]{dCM}, so proper base change gives
\[
 {}^p\!\mathcal{H}^i\bigl(Rh_{\Lambda*} \QQ_{M_\Lambda}[d_\beta - 1]\bigr)
 \simeq (j^* \mathcal{P}_i)[-1].
\]
By the decomposition theorem \cite{BBD} and purity (noting that $M_\Lambda$ may have odd cohomology),
\[
 E_s(M_\Lambda) = \sum_{i,k} (-s)^{d_\beta - 1 + i + k}
 \dim \mathbb{H}^k\bigl(\Lambda, (j^* \mathcal{P}_i)[-1]\bigr).
\]
Combined with \eqref{app:quot-hyp}, this expresses $Q_\beta(q)$ directly in terms of $Rh_* \QQ_{M_\beta}$ and its restriction to $\Lambda$ whenever $2g < w$, and up to the finite term $q^w (\# Z_\Lambda)$ when $2g = w$.

\medskip \noindent\textbf{Acknowledgments.} The author thanks Sheldon Katz and Michel van Garrel for introducing him to this problem. This work was supported by JSPS KAKENHI Grant Number JP25K17226 and by World Premier International Research Center Initiative (WPI), MEXT, Japan.

\medskip
\noindent\textbf{Use of AI tools.}
The author used ChatGPT to assist with drafting and revising the exposition and organizing parts of the manuscript. It was also used to discuss mathematical arguments and suggest points for further verification. The author takes full responsibility for the final text, including the mathematical arguments and references.
\raggedbottom

\end{document}